\documentclass[12pt]{article}

\usepackage[a4paper,margin=2.5cm]{geometry}
\usepackage{amsmath,amssymb,amsthm,mathtools}
\usepackage{enumitem}
\usepackage{microtype}
\usepackage{bm}
\usepackage{bbm}
\usepackage[
  colorlinks=true,
  linkcolor=blue,
  citecolor=blue,
  urlcolor=blue
]{hyperref}
\usepackage[numbers,sort&compress]{natbib}

\numberwithin{equation}{section}

\newtheorem{theorem}{Theorem}[section]
\newtheorem{lemma}[theorem]{Lemma}

\theoremstyle{definition}

\newtheorem{remark}[theorem]{Remark}

\newcommand{\R}{\mathbb R}
\newcommand{\Pn}{\mathcal P^n}
\newcommand{\Pno}{\mathcal P_o^n}
\newcommand{\Ptwoo}{\mathcal P_o^2}
\newcommand{\Sym}{\operatorname{Sym}}
\newcommand{\Alt}{\operatorname{Alt}}

\newcommand{\relint}{\operatorname{relint}}

\newcommand{\aff}{\operatorname{aff}}
\newcommand{\sgn}{\operatorname{sgn}}

\newcommand{\SL}{\mathrm{SL}}

\title{A Classification of $\mathrm{SL}(n)$-Covariant Tensor Valuations on Polytopes}
\author{Chunna Zeng* and Yanchen Yin}
\date{}

\begin{document}
\maketitle

\begin{abstract}
A complete classification of \(\SL(n)\)-covariant tensor valuations of order \(p\) on polytopes in \(\R^n\) is obtained for \(n\ge p\), without any regularity assumptions or symmetry restrictions on the tensors.
Beyond recovering known symmetric tensor valuations, our classification reveals
nonsymmetric counterparts associated with the cross tensor, facet-cross tensors,
and the Levi--Civita tensor.
A Minkowski-type relation is further established for the facet-cross valuations.
\end{abstract}

\begingroup
\renewcommand{\thefootnote}{}
\begin{NoHyper}
\footnotetext{%
\setlength{\parindent}{1.8em}%
2020 \textit{Mathematics subject classification.}
52B45, 52A20, 52B11.\par
\textit{Key words and phrases.}
nonsymmetric tensor; valuations; $\SL(n)$-covariance;
polytopes.\par
\textit{*Corresponding author.} Chunna Zeng.
}
\end{NoHyper}
\endgroup

\section{Introduction}
A map $Z:\mathcal{S}\to\langle A,+\rangle$
defined on a collection $\mathcal{S}$ of subsets of $\R^n$
and taking values in an abelian semigroup $\langle A,+\rangle$
is called a valuation if
\[
 Z(P\cup Q)+Z(P\cap Q)=Z(P)+Z(Q)
\]
whenever $P,Q,P\cup Q,P\cap Q\in\mathcal{S}$.
A valuation on polytopes is called simple if it vanishes on all polytopes of dimension less than $n$.
Valuation theory plays a central role in convex geometric
analysis and integral geometry.
Its origins can be traced back to Dehn’s solution of Hilbert’s third problem~\cite{Dehn1901}.
He constructed a simple, rigid motion invariant
valuation in dimensions $n\ge3$ that is not a multiple
of volume.
Hadwiger's classification theorem~\cite{Hadwiger}, established
in the 1950s, is a cornerstone of valuation theory.
It states that every continuous, rigid-motion
invariant, real-valued valuation on convex bodies is a linear
combination of the intrinsic volumes.
A functional counterpart of Hadwiger's theorem was established
by Colesanti, Ludwig, and Mussnig
\cite{ColesantiLudwigMussnigHadwigerI,
ColesantiLudwigMussnigHadwigerII,
ColesantiLudwigMussnigHadwigerIII,
ColesantiLudwigMussnigHadwigerIV}.
Valuations have also been studied from a differential geometric
viewpoint (see, e.g.,
\cite{AleskerManifolds,AleskerBernigConvolution}).
For further background on valuation theory and its developments, see
\cite{AleskerValuations,KlainRota,
LudwigSurvey,LudwigMussnigSurvey,Schneider}.

Tensor valuations are valuations with values in tensor spaces.
The study of tensor valuations was initiated by McMullen
\cite{McMullenTensor} and received increasing attention
following Alesker's groundbreaking work \cite{AleskerRot}.
The techniques developed in \cite{AleskerRot} 
enabled Alesker to charactize Minkowski tensors compatible with
rigid motions \cite{AleskerIso}.
In recent decades, tensor valuations have been studied
intensively (see, e.g.,
\cite{AleskerBernigSchuster2011,BernigHugKinematic,
BoroczkyDomokosSolanes2021,Dare2024,HugSchneiderLocal,
HugSchneiderSchusterIntegral,HugWeis2018,Wannerer2014}).
Their study is partly motivated by their applications
to the analysis of morphology and anisotropy of spatial
structures; see \cite{JensenKiderlen}.

An important problem in affine valuation theory is to
classify tensor valuations compatible with the
special linear group $\SL(n)$.
To introduce two basic examples, let $n\ge2$ and $p\ge0$
be integers.
Denote by $(\R^n)^{\otimes p}$ the space of tensors
of order $p$ on $\R^n$ and by $\Sym^p(\R^n)$ its subspace
of symmetric tensors.
We use the convention
$(\R^n)^{\otimes0}=\Sym^0(\R^n)=\R$.
The maps
$M^{p,0},M^{0,p}:\mathcal P_{(o)}^n\to\Sym^p(\R^n)$
are defined by
\[
 M^{p,0}(P)=\int_P x^{\otimes p}\,dx,
 \qquad
 M^{0,p}(P)=
 \int_{\mathbb S^{n-1}}
 h_P(u)^{-p}u^{\otimes p}\,dV_P(u).
\]
Here $\mathcal P_{(o)}^n$ denotes the class of convex
polytopes in $\R^n$ containing the origin in their interiors,
$\mathbb S^{n-1}$ is the unit sphere in $\R^n$, and
$x^{\otimes p}$ is the $p$-fold tensor power of $x\in\R^n$.
The support function $h_P$ and the cone-volume measure
$V_P$ of $P$ are defined in Section~\ref{sec:basic-generators}.
The valuations $M^{p,0}$ and $M^{0,p}$ are
$\SL(n)$-covariant and $\SL(n)$-contravariant,
respectively.
For $p=0$, both tensors reduce to the volume.
For $p=1$, $M^{1,0}(P)$ is the moment vector of $P$,
equal to its volume multiplied by its centroid,
whereas $M^{0,1}(P)=0$.
For $p=2$,
$M^{2,0}(P)$ and $M^{0,2}(P)$ are associated with
the classical Legendre ellipsoid and the
Lutwak--Yang--Zhang ellipsoid, respectively
\cite{LudwigMatrix,LutwakYangZhangEllipsoid}.
For even integers $p\ge2$, the tensors
$M^{p,0}(P)$ and $M^{0,p}(P)$ determine the
$L_p$ moment body and the $L_p$ projection body
of $P$, respectively.

For \(p>0\), the tensors \(M^{p,0}(P)\) and \(M^{0,p}(P)\) can be viewed as \(p\)-linear symmetric forms, given by
\[
 M^{p,0}(P)(x,\ldots,x)
 =\int_P \langle x,y\rangle^p\,dy,
 \qquad
 M^{0,p}(P)(x,\ldots,x)
 =\int_{\mathbb S^{n-1}}
   \frac{\langle x,u\rangle^p}{h_P(u)^p}\,dV_P(u)
\]
for every $x\in\R^n$, where $\langle\cdot,\cdot\rangle$
denotes the Euclidean inner product.
These integral representations are related to
the support functions of the $L_p$ moment body $M_pP$
and the $L_p$ projection body $\Pi_pP$, given by
\[
 h_{M_pP}(x)^p
 =\int_P |\langle x,y\rangle|^p\,dy,
 \qquad
 h_{\Pi_pP}(x)^p
 =\int_{\mathbb S^{n-1}}
   \frac{|\langle x,u\rangle|^p}{h_P(u)^p}\,dV_P(u).
\]
The $L_p$ moment bodies and $L_p$ projection bodies
play a central role in the $L_p$ Brunn--Minkowski theory
\cite{Schneider,LutwakBMF1,LutwakBMF2,
ChouWangLp,HaberlSchusterIsoperimetric,LutwakYangZhangLp}.
Characterizations of these operators have been obtained
in the framework of Minkowski valuations; see
\cite{LudwigMinkowski,ParapatitsCovariant,
ParapatitsContravariant,LiLengLp}.

Closely related to these developments in the
$L_p$ Brunn--Minkowski theory are characterization
results for affine valuations obtained by Ludwig
\cite{LudwigOrigin,LudwigMoment,LudwigMatrix,
LudwigFisher,LudwigCovariance}
and by Ludwig and Reitzner \cite{LudwigReitzner2010}.

Denote by $\Pn$ the class of nonempty convex polytopes
in $\R^n$.
The subclass of polytopes containing the origin is
denoted by $\Pno$.
Building on earlier work of Ludwig and Reitzner \cite{LudwigReitzner2010}, 
Haberl and Parapatits \cite{HaberlParapatits} classified measurable $\SL(n)$-covariant symmetric tensor valuations on $\mathcal P_{(o)}^n$ for $p\ge2$ and $n\ge3$.
\begin{theorem}[{\cite{HaberlParapatits}}]
Let $n\ge3$ and $p\ge2$ be integers.
A map
$Z:\mathcal P_{(o)}^n\to\Sym^p(\R^n)$
is a measurable $\SL(n)$-covariant valuation
if and only if there exist constants
$c_1,c_2\in\R$ such that
\[
 Z(P)=c_1M^{p,0}(P)+c_2M^{0,p}(P^*)
\]
for every $P\in\mathcal P_{(o)}^n$,
where $P^*$ denotes the polar body of $P$.
\end{theorem}

For $p=0$ and $p=1$, related classification results 
under regularity assumptions were obtained in \cite{HaberlParapatits2014,HaberlParapatits2016}, respectively. 
On $\Pno$ and $\Pn$, classifications without regularity
assumptions have been obtained for $p=0,1,2$; see
\cite{LudwigReitzner,ZengMaVector,LiMaWangVector,
MaMatrix,MaWangMatrix,Wang,ZengZhouMatrix}.
For $p=0$, Ludwig and Reitzner \cite{LudwigReitzner}
extended the work of Haberl and Parapatits
\cite{HaberlParapatits2014,HaberlParapatits2016,HaberlParapatits}
on $\SL(n)$-invariant valuations to $\Pno$ and $\Pn$.
For $p=1$ and $n\ge3$, the first author and Ma
\cite{ZengMaVector} characterized the moment vector
among $\SL(n)$-covariant valuations on $\Pno$.
For $p=2$ and $n\ge3$, Ma \cite{MaMatrix}
characterized the moment matrix among
$\SL(n)$-covariant symmetric matrix-valued valuations
on $\Pno$.
Wang \cite{Wang} subsequently removed the symmetry
assumption in the covariant case, and his results
include the case $p=2$ of our classification.
Recently, the first author and Cheng \cite{ZengSym}
obtained the following classification of
$\SL(n)$-covariant symmetric tensor valuations
without regularity assumptions, where $[o,P]$ 
denotes the convex hull of $\{o\}\cup P$.
\begin{theorem}[{\cite{ZengSym}}]
\label{thm:background-symmetric-all}
Let $n\ge3$ and $p\ge1$ be integers.
A map $Z:\Pn\to\Sym^p(\R^n)$ is an
$\SL(n)$-covariant valuation if and only if
there exist constants $c_1,c_2\in\R$ such that
\[
 Z(P)=c_1M^{p,0}(P)+c_2M^{p,0}([o,P])
\]
for every $P\in\Pn$.
\end{theorem}
For the contravariant case, 
Li and Ma \cite{LiMa} extended the work
of Haberl and Parapatits to $\SL(n)$-contravariant
tensor valuations of orders $2\le p\le n$ on $\Pno$
and $\Pn$, without symmetry or regularity assumptions.
Their results identify additional terms involving
cross tensors and the Levi--Civita tensor
at orders $p=n-1$ and $p=n$.

Motivated by these results, we extend the work of
the first author and Cheng \cite{ZengSym}
to general tensor valuations of orders
$2\le p\le n$ on $\Pno$ and $\Pn$,
without imposing symmetry or regularity assumptions.
To state our results, we introduce the following
definitions and notations.
Every tensor in $(\R^n)^{\otimes p}$ is a linear
combination of pure tensors of the form
$y_1\otimes\cdots\otimes y_p$,
where $y_1,\ldots,y_p\in\R^n$.
For $x_1,\ldots,x_p\in\R^n$, such a tensor acts by
\[
 (y_1\otimes\cdots\otimes y_p)(x_1,\ldots,x_p)
 =\prod_{j=1}^p\langle y_j,x_j\rangle.
\]
Extending this evaluation by linearity identifies
tensors in $(\R^n)^{\otimes p}$ with $p$-linear forms.
For $\mathbbm{t}\in(\R^n)^{\otimes p}$ and
$\phi\in\operatorname{GL}(n)$, denote by
$\phi\cdot\mathbbm{t}$ the tensor satisfying
\[
 (\phi\cdot\mathbbm{t})(x_1,\ldots,x_p)
 =\mathbbm{t}(\phi^t x_1,\ldots,\phi^t x_p)
\]
for all $x_1,\ldots,x_p\in\R^n$.
Let $\mathcal Q^n$ be either $\Pno$ or $\Pn$.
A map $Z:\mathcal Q^n\to(\R^n)^{\otimes p}$ is called
$\SL(n)$-covariant or $\SL(n)$-contravariant if, respectively,
\[
 Z(\phi P)=\phi\cdot Z(P)
 \quad\text{or}\quad
 Z(\phi P)=\phi^{-t}\cdot Z(P)
\]
for every $P\in\mathcal Q^n$ and every $\phi\in\SL(n)$,
where $\phi^{-t}$ denotes the inverse transpose of $\phi$.

We establish a complete classification of
$\SL(n)$-covariant tensor valuations on $\Pno$
for $n\ge p\ge2$,
without regularity or symmetry assumptions.
For the case $n-2\ge p$, every
$\SL(n)$-covariant tensor valuation is symmetric.
\begin{theorem}\label{thm:mainPo-low}
Let $n-2\ge p\ge2$.
A map $Z:\Pno\to(\R^n)^{\otimes p}$ is an
$\SL(n)$-covariant valuation if and only if there exists
constant $c\in\R$ such that
\[
 Z(P)=cM^{p,0}(P)
\]
for every \(P\in\Pno\).
\end{theorem}
For the case $p=n-1$, the cross tensor gives rise to
additional nonsymmetric terms.
For $y\in\R^n$, define the $(n-1)$st-order cross tensor by
\[
 y^\times(x_1,\ldots,x_{n-1})
 :=\det(x_1,\ldots,x_{n-1},y).
\]
For $P\in\mathcal{P}^n$ and $u\in \mathbb S^{n-1}$, let
$F(P,u)=\{x\in P:\langle x,u\rangle=h_P(u)\}
$
denote the support set of $P$ in the direction $u$. Set
\[
\mathcal{N}(P)=\{u\in \mathbb S^{n-1}:\dim F(P,u)=n-1\}
\]
and
\[
\mathcal{N}_o(P)=\{u\in\mathcal{N}(P):o\notin
\operatorname{aff}F(P,u)\}.
\]
For a full-dimensional polytope $P$, the set $\mathcal{N}(P)$
consists precisely of the outer unit normals to the facets of $P$.
For $u\in \mathbb S^{n-1}$, we also set $V(P,u):=V_P(\{u\})$.
A function $\zeta:[0,\infty)\to\R$ is called
a Cauchy function if
$\zeta(s+t)=\zeta(s)+\zeta(t)$
for all $s,t\ge0$.
For a Cauchy function $\zeta:[0,\infty)\to\R$,
define the facet vector (see \cite{LiMaWangVector})
by
\[
 M_\zeta^{0,1}(P)
 :=
 \sum_{u\in \mathcal{N}_o(P)}
 \frac{\zeta(V(P,u))}{h_P(u)}\,u
\]
for every $P\in\Pno$. 
The unique extension of $\zeta$ to $\R$ is
defined by $\zeta(-t)=-\zeta(t)$ for $t>0$.
With this extension, the defining formula for
$M_\zeta^{0,1}$ applies to every $P\in\Pn$.

\begin{theorem}\label{thm:mainPo-cross}
Let $n\ge3$.
A map $Z:\Pno\to(\R^n)^{\otimes(n-1)}$ is an
$\SL(n)$-covariant valuation if and only if there exist constant
$c\in\R$ and a Cauchy function $\zeta:[0,\infty)\to\R$
such that
\[
 Z(P)=cM^{n-1,0}(P)
      +\bigl(M_\zeta^{0,1}(P)\bigr)^\times
\]
for every \(P\in\Pno\).
\end{theorem}
For the case $p=n$, nonsymmetric tensor valuations also arise.
The moment vector of $F(P,u)$ is defined by
$m_n(F(P,u))=\int_{F(P,u)}x\,d\mathcal H^{n-1}(x)$,
where $\mathcal H^{n-1}$ denotes
$(n-1)$-dimensional Hausdorff measure.
The map
\[
P\mapsto\sum_{u\in \mathcal{N}_o(P)}
m_n(F(P,u))\otimes u^\times
\]
is a simple $\SL(n)$-covariant tensor valuation,
as are all its permutations.
Denote by $S_p$ the symmetric group on $\{1,\ldots,p\}$.
For $\tau\in S_p$ and $\mathbbm{t}\in(\R^n)^{\otimes p}$,
define $\tau\mathbbm{t}$ by
\[
 (\tau\mathbbm{t})(x_1,\ldots,x_p)
 =
 \mathbbm{t}(x_{\tau^{-1}(1)},\ldots,x_{\tau^{-1}(p)})
\]
for all $x_1,\ldots,x_p\in\R^n$.
For $1\le k\le n$, denote by $\tau_k$ the cyclic
permutation $(1\,2\,\cdots\,k)$, with
$\tau_1=\operatorname{id}$.
Thus $\tau_k$ moves the first tensor slot to the $k$th
position while preserving the relative order of the
remaining slots:
\[
 (\tau_k\mathbbm{t})(x_1,\ldots,x_n)
 =
 \mathbbm{t}(x_k,x_1,\ldots,x_{k-1},x_{k+1},\ldots,x_n).
\]
To establish the classification for $p=n$,
we derive a Minkowski-type relation among
these valuations, as stated in
Theorem~\ref{thm:B-relation}.

For $p=n$, the classification is first established
for $n\ge3$.
\begin{theorem}\label{thm:mainPo-top}
Let $n\ge3$.
A map $Z:\Pno\to(\R^n)^{\otimes n}$ is an
$\SL(n)$-covariant valuation if and only if there exist
constants $c,c_0,c_0',c_k$ $(1\le k\le n-1)$
and a Cauchy function $\eta:[0,\infty)\to\R$
such that
\begin{equation}\label{eq:thm-origin-pn}
\begin{aligned}
 Z(P)={}&cM^{n,0}(P)
 +\sum_{k=1}^{n-1}c_k\,\tau_k\left(
   \sum_{u\in \mathcal{N}_o(P)}
   m_n(F(P,u))\otimes u^\times
 \right)\\
 &+\Bigl(
   c_0'(-1)^{\dim P}\mathbbm{1}_{\relint P}(o)
   +c_0V_0(P)+\eta(V_n(P))
 \Bigr)\mathcal E
\end{aligned}
\end{equation}
for every $P\in\Pno$.
\end{theorem}
Here $\mathcal E$ denotes the Levi--Civita tensor,
$V_0$ the Euler characteristic, and $V_n$ the
$n$-dimensional volume.
The indicator function $\mathbbm{1}_{P}$
is given by $\mathbbm{1}_{P}(x)=1$ if
$x\in P$ and $\mathbbm{1}_{P}(x)=0$
otherwise.

Next, consider the case $n=2$.
An additional valuation introduced by Wang \cite{Wang}
appears in the classification.
Define the map
$\mathbb E:\Ptwoo\to(\R^2)^{\otimes2}$ by
\[
\mathbb E(P)=
\begin{cases}
v^{\otimes2}+w^{\otimes2},
&\text{if }\dim P=2\text{ and }[o,v],[o,w]\text{ are edges of }P,\\[5pt]
v^{\otimes2}+w^{\otimes2},
&\text{if }\dim P=2\text{ and }[v,w]\text{ is an edge of }P
\text{ with }o\in\relint[v,w],\\[5pt]
2(v^{\otimes2}+w^{\otimes2}),
&\text{if }\dim P=1\text{ and }P=[v,w]
\text{ with }o\in [v,w],\\[5pt]
0,&\text{otherwise}.
\end{cases}
\]

\begin{theorem}\label{thm:planar}
Let $n=2$.
A map $Z:\Ptwoo\to(\R^2)^{\otimes2}$ is an
$\SL(2)$-covariant valuation if and only if there exist
constants $b,c,c_0,c_0',c_1\in\R$ and Cauchy functions
$\zeta,\eta:[0,\infty)\to\R$ such that
\begin{equation}\label{eq:planar}
\begin{aligned}
 Z(P)={}&cM^{2,0}(P)+b\mathbb E(P)
   +\sum_{u\in \mathcal{N}_o(P)}
    \frac{\zeta(V(P,u))}{h_P(u)^2}\,(u^\times)^{\otimes2}
    +c_1\sum_{u\in \mathcal{N}_o(P)}m_2(F(P,u))\otimes u^\times\\
 &+\Bigl(c_0'(-1)^{\dim P}\mathbbm{1}_{\relint P}(o)
    +c_0V_0(P)+\eta(V_2(P))\Bigr)\mathcal E
\end{aligned}
\end{equation}
for every $P\in\Ptwoo$.
\end{theorem}

The facet-cross valuations satisfy the following
Minkowski-type relation.
\begin{theorem}\label{thm:B-relation}
Let $n\ge2$. For every $P\in\Pn$,
\begin{equation}\label{eq:B-relation}
 \sum_{k=1}^{n}(-1)^{n-k}
 \tau_k\left(
  \sum_{u\in \mathcal{N}_o(P)}
  m_n(F(P,u))\otimes u^\times
 \right)
 =
 nV_n(P)\mathcal E.
\end{equation}
\end{theorem}

\section{Preliminaries}\label{sec:basic-generators}
Throughout, we work in the Euclidean space $\mathbb{R}^n$ with its
standard basis $e_1,\ldots,e_n$. Set $e=e_1+\cdots+e_n$.
Let $I=(e_1,\ldots,e_n)$ be the identity matrix and
$E_{ij}=e_i e_j^t$ be the standard matrix units.
Denote by $[x_1,\ldots,x_k]$ the convex hull of
$x_1,\ldots,x_k\in\R^n$.
For $1\le d\le n$, two special simplices are
the $d$-dimensional standard simplex
$T^d=[o,e_1,\ldots,e_d]$ and 
$\widetilde T^{d-1}=[e_1,\ldots,e_d]$, which is a 
$(d-1)$-dimensional simplex.
For $1\le i\le d$, let
$\widehat T_i^{\,d-1}
=[o,e_1,\ldots,\widehat e_i,\ldots,e_d]$,
where $\widehat e_i$ indicates that $e_i$ is omitted.
Set $T^0=\{o\}$.
The affine hull, dimension, relative interior, and boundary
of a given set in $\R^n$ are denoted by
$\aff$, $\dim$, $\relint$, and $\partial$, respectively.

For $P\in\mathcal P^n$, its support function is defined by
$h_P(u)=\max\limits_{x\in P}\langle x,u\rangle$ for $u\in\R^n$.
For a full-dimensional polytope $P$,
 its surface area measure
$S_P$ is defined by 
$S_P(\omega)=\mathcal H^{n-1}(\nu_P^*(\omega))$
for every Borel set $\omega\subset\mathbb S^{n-1}$,
where
$$\nu_P^*(\omega)=\{x\in\partial P:
\langle x,u\rangle=h_P(u)
\text{ for some }u\in\omega\}$$
is the reverse Gauss image of $\omega$.
For a lower-dimensional polytope $P$, choose $u_0\in \mathbb S^{n-1}$ orthogonal to
$\operatorname{aff}P$ and set
$S_P=\mathcal H^{n-1}(P)
(\delta_{-u_0}+\delta_{u_0})$, where $\delta_u$ denotes the Dirac measure at $u$.
The cone-volume measure $V_P$ of $P$ is the signed
measure given by
$V_P(\omega):=\frac1n\int_\omega
h_P(u)\,dS_P(u)$ for any Borel set
$\omega\subset\mathbb S^{n-1}$.
Thus, for every $u\in \mathbb S^{n-1}$,
$V(P,u)=\frac1n h_P(u)\mathcal H^{n-1}(F(P,u))$.

Let $\Alt^p(\R^n)$
denote the subspace of antisymmetric tensors in $(\mathbb{R}^n)^{\otimes p}$.
For $\mathbbm{t}\in(\R^n)^{\otimes p}$, its components
with respect to the standard basis are given by $\mathbbm{t}_{i_1\cdots i_p}
=\mathbbm{t}(e_{i_1},\ldots,e_{i_p})$,
where $i_1,\ldots,i_p\in\{1,\ldots,n\}$.
Thus
\[
 \mathbbm{t}
 =
 \sum_{i_1,\ldots,i_p=1}^n
 \mathbbm{t}_{i_1\cdots i_p}\,
 e_{i_1}\otimes\cdots\otimes e_{i_p}.
\]
The symmetrization and antisymmetrization of
$\mathbbm{t}\in(\R^n)^{\otimes p}$ are defined by
\[
 \Sym\mathbbm{t}
 =\frac{1}{p!}\sum_{\tau\in S_p}\tau\mathbbm{t},
 \qquad
 \Alt\mathbbm{t}
 =\frac{1}{p!}\sum_{\tau\in S_p}
 \sgn(\tau)\tau\mathbbm{t}.
\]
For $\tau\in S_p$,
$\mathbbm{s},\mathbbm{t}\in(\R^n)^{\otimes p}$,
and $a,b\in\R$, we have
\[
\begin{aligned}
\bigl(\tau(a\mathbbm{s}+b\mathbbm{t})\bigr)(x_1,\ldots,x_p)
&=(a\mathbbm{s}+b\mathbbm{t})
 (x_{\tau^{-1}(1)},\ldots,x_{\tau^{-1}(p)})\\
&=a(\tau\mathbbm{s})(x_1,\ldots,x_p)
 +b(\tau\mathbbm{t})(x_1,\ldots,x_p)
\end{aligned}
\]
for all $x_1,\ldots,x_p\in\R^n$.
Thus, each permutation acts linearly on $(\R^n)^{\otimes p}$,
and so do $\Sym$ and $\Alt$.
For any $\sigma,\tau\in S_p$, it follows from the definition that
$\sigma(\tau\mathbbm{t})=(\tau\sigma)\mathbbm{t}.$
Thus, reindexing the sums by $\rho=\tau\sigma$, we obtain
\[
 \sigma(\Sym\mathbbm{t})
 =\frac{1}{p!}\sum_{\tau\in S_p}\sigma(\tau\mathbbm{t})
 =\frac{1}{p!}\sum_{\tau\in S_p}(\tau\sigma)\mathbbm{t}
 =\frac{1}{p!}\sum_{\rho\in S_p}\rho\mathbbm{t}
 =\Sym\mathbbm{t}
\]
and
\[
 \sigma(\Alt\mathbbm{t})
 =\frac{1}{p!}\sum_{\tau\in S_p}
 \sgn(\tau)(\tau\sigma)\mathbbm{t}
 =\frac{1}{p!}\sum_{\rho\in S_p}
 \sgn(\rho\sigma^{-1})\rho\mathbbm{t}
 =\sgn(\sigma)\Alt\mathbbm{t}.
\]
Consequently,
$\Sym\mathbbm{t}\in\Sym^p(\R^n)$
and $\Alt\mathbbm{t}\in\Alt^p(\R^n)$.
Moreover,
\[
\begin{alignedat}{2}
 \Sym\mathbbm{t}
 &=\frac{1}{p!}\sum_{\tau\in S_p}\mathbbm{t}
 =\mathbbm{t}
 &\qquad&\text{for }\mathbbm{t}\in\Sym^p(\R^n),\\[4pt]
 \Alt\mathbbm{t}
 &=\frac{1}{p!}\sum_{\tau\in S_p}
 \sgn(\tau)^2\mathbbm{t}
 =\mathbbm{t}
 &\qquad&\text{for }\mathbbm{t}\in\Alt^p(\R^n).
\end{alignedat}
\]
Hence $\Sym$ and $\Alt$ are linear projections onto
$\Sym^p(\R^n)$ and $\Alt^p(\R^n)$, respectively.
For $\tau\in S_p$, $\phi\in\operatorname{GL}(n)$,
and $\mathbbm{t}\in(\R^n)^{\otimes p}$, we have
\begin{equation}\label{eq:permutation-commute}
\begin{aligned}
 \bigl(\tau(\phi\cdot\mathbbm{t})\bigr)(x_1,\ldots,x_p)
 &=(\phi\cdot\mathbbm{t})
 (x_{\tau^{-1}(1)},\ldots,x_{\tau^{-1}(p)})\\
 &=\mathbbm{t}(\phi^t x_{\tau^{-1}(1)},\ldots,
 \phi^t x_{\tau^{-1}(p)})\\
 &=(\tau\mathbbm{t})(\phi^t x_1,\ldots,\phi^t x_p)\\
 &=\bigl(\phi\cdot(\tau\mathbbm{t})\bigr)(x_1,\ldots,x_p).
\end{aligned}
\end{equation}
for all $x_1,\ldots,x_p\in\R^n$. Thus
\[
\begin{aligned}
 \Sym(\phi\cdot\mathbbm{t})
 &=\frac{1}{p!}\sum_{\tau\in S_p}
 \tau(\phi\cdot\mathbbm{t})=\frac{1}{p!}\sum_{\tau\in S_p}
 \phi\cdot(\tau\mathbbm{t})
 =\phi\cdot\Sym\mathbbm{t},\\
 \Alt(\phi\cdot\mathbbm{t})
 &=\frac{1}{p!}\sum_{\tau\in S_p}
 \sgn(\tau)\,\tau(\phi\cdot\mathbbm{t})=\frac{1}{p!}\sum_{\tau\in S_p}
 \sgn(\tau)\,\phi\cdot(\tau\mathbbm{t})
 =\phi\cdot\Alt\mathbbm{t}.
\end{aligned}
\]
Consequently, if $Z:\mathcal Q^n\to(\mathbb R^n)^{\otimes p}$ is an $\operatorname{SL}(n)$-covariant
valuation, then 
\[
\operatorname{Sym}Z:=\operatorname{Sym}\circ Z,
\qquad
\operatorname{Alt}Z:=\operatorname{Alt}\circ Z.
\]
are also  $\SL(n)$-covariant valuations.

\subsection{The decomposition of
\texorpdfstring{$\SL(n)$}{SL(n)}-covariant valuations}
\label{sec:parity}

Let
$\SL^\pm(n)=\{\phi\in\operatorname{GL}(n):\det\phi=\pm1\}$.
For $\varepsilon\in\{0,1\}$, a map
$Z:\mathcal Q^n\to(\R^n)^{\otimes p}$ is called
$\SL^\pm(n)$-$\varepsilon$-covariant if
\[
 Z(\phi P)
 =
 (\det\phi)^\varepsilon\,(\phi\cdot Z(P))
\]
for every $P\in\mathcal Q^n$ and $\phi\in\SL^\pm(n)$.
Denote by
$\operatorname{TVal}(\mathcal Q^n;(\R^n)^{\otimes p})$
the space of $\SL(n)$-covariant valuations
$Z:\mathcal Q^n\to(\R^n)^{\otimes p}$,
and by
$\operatorname{TVal}_{\varepsilon}
(\mathcal Q^n;(\R^n)^{\otimes p})$
the space of $\SL^\pm(n)$-$\varepsilon$-covariant
valuations $Z:\mathcal Q^n\to(\R^n)^{\otimes p}$.

Following Haberl and Parapatits \cite{HaberlParapatits},
we decompose
$Z\in\operatorname{TVal}(\mathcal Q^n;(\R^n)^{\otimes p})$
as follows.
Fix $\theta\in\SL^\pm(n)$ with $\det\theta=-1$.
Define
\[
 Z^\varepsilon(P)
 :=
 \frac12\bigl(
 Z(P)+(-1)^\varepsilon\theta\cdot Z(\theta^{-1}P)
 \bigr)
\]
for every $P\in\mathcal Q^n$.
Then $Z^0$ and $Z^1$ are independent of the choice of $\theta$.
Moreover, $Z=Z^0+Z^1$, where $Z^\varepsilon\in\operatorname{TVal}_\varepsilon
(\mathcal{Q}^n;(\mathbb{R}^n)^{\otimes p})$
for $\varepsilon\in\{0,1\}$. Thus,
\[
 \operatorname{TVal}(\mathcal Q^n;(\R^n)^{\otimes p})
 =
 \operatorname{TVal}_0(\mathcal Q^n;(\R^n)^{\otimes p})
 \oplus
 \operatorname{TVal}_1(\mathcal Q^n;(\R^n)^{\otimes p}).
\]
If $Z$ is simple, then so are $Z^0$ and $Z^1$.

\subsection{The Levi--Civita tensor}\label{Levi-Civita tensor}
For $\alpha_1,\ldots,\alpha_n\in\{1,\ldots,n\}$, define
the Levi--Civita symbols by
\[
\mathcal E_{\alpha_1\cdots\alpha_n}
=
\begin{cases}
\sgn\!\left(
\begin{smallmatrix}
1&\cdots&n\\
\alpha_1&\cdots&\alpha_n
\end{smallmatrix}
\right),
&\text{if }\alpha_1,\ldots,\alpha_n
 \text{ are pairwise distinct},\\
0,&\text{otherwise}.
\end{cases}
\]
The Levi--Civita tensor $\mathcal E\in(\R^n)^{\otimes n}$
is given by
\[
\mathcal E
=
\sum_{\alpha_1,\ldots,\alpha_n=1}^{n}
\mathcal E_{\alpha_1\cdots\alpha_n}\,
e_{\alpha_1}\otimes\cdots\otimes e_{\alpha_n}.
\]
Since 
$\mathcal E_{\alpha_1\cdots\alpha_n}
=\det(e_{\alpha_1},\ldots,e_{\alpha_n})$,
it follows that
\[
 \mathcal E(x_1,\ldots,x_n)=\det(x_1,\ldots,x_n)
\]
for all $x_1,\ldots,x_n\in\R^n$.
In particular, $\mathcal E$ spans the one-dimensional
space $\Alt^n(\R^n)$, that is,
$\Alt^n(\R^n)=\operatorname{span}\{\mathcal E\}.$
For every $\phi\in\SL^\pm(n)$,
\[
\begin{aligned}
(\phi\cdot\mathcal E)(x_1,\ldots,x_n)
=\mathcal E(\phi^t x_1,\ldots,\phi^t x_n)
=\det(\phi^t x_1,\ldots,\phi^t x_n)
=(\det\phi)\mathcal E(x_1,\ldots,x_n).
\end{aligned}
\]
Thus, $\phi\cdot\mathcal E=(\det\phi)\mathcal E.$ It follows that the constant map $P\mapsto\mathcal E$ is both
$\SL^\pm(n)$-invariant and $\SL^\pm(n)$-$1$-covariant.
Moreover, for any $\mathrm{SL}(n)$-invariant valuation
$f:\mathcal Q^n\to\mathbb R$, the map $P\mapsto f(P)\mathcal E$
is an $\mathrm{SL}(n)$-covariant tensor valuation.

For $1\leq i\leq n$, we identify the coordinate hyperplane
$e_i^\perp=\{x\in\mathbb R^n:\langle x,e_i\rangle=0\}$
with $\mathbb R^{n-1}$ via the ordered orthonormal basis
$(e_1,\ldots,\widehat e_i,\ldots,e_n)$, where $\widehat{e_i}$ indicates that $e_i$ is omitted.
The Levi--Civita symbols on $e_i^\perp$ 
are defined by
\[
\mathcal E^{e_i^\perp}_{\alpha_1\cdots\alpha_{n-1}}
=
\det\nolimits_{n-1}
(e_{\alpha_1},\ldots,e_{\alpha_{n-1}}),
\]
where $\alpha_1,\ldots,\alpha_{n-1}
\in\{1,\ldots,n\}\setminus\{i\}.$

\subsection{Dissections of the standard simplex}
\label{section3}
For \(0<\lambda<1\), define the hyperplane
\[
H_\lambda
=
\left\{
x\in\mathbb R^n:
\langle x,(1-\lambda)e_1-\lambda e_2\rangle=0
\right\}.
\]
Let \(H_\lambda^-\) and \(H_\lambda^+\) denote the closed half-spaces bounded by \(H_\lambda\), given by
\[
H_\lambda^-=
\left\{x\in\mathbb R^n:
\langle x,(1-\lambda)e_1-\lambda e_2\rangle\leq 0
\right\},
\]
and
\[
H_\lambda^+=
\left\{x\in\mathbb R^n:
\langle x,(1-\lambda)e_1-\lambda e_2\rangle\geq 0
\right\}.
\]
Let $Z\in\operatorname{TVal}
(\Pno;(\R^n)^{\otimes p})$.
The valuation property of $Z$ yields
\begin{equation}\label{eq:simplex-cut}
 Z(sT^d)+Z(sT^d\cap H_\lambda)
 =
 Z(sT^d\cap H_\lambda^-)
 +Z(sT^d\cap H_\lambda^+)
\end{equation}
for $s>0$ and $2\le d\le n$.
In particular, if $Z$ is simple, then $Z(sT^n\cap H_\lambda)=0$.

For $d<n$, define $\phi_1, \psi_1\in\SL(n)$
by
\[
\phi_1 e_1=\lambda e_1+(1-\lambda)e_2,
\quad
\phi_1 e_2=e_2,
\quad
\phi_1 e_n=\lambda^{-1}e_n,
\quad
\phi_1 e_i=e_i,
\quad
 3\le i\le n-1,
\]
and 
\[
\psi_1 e_1=e_1,
\quad
\psi_1 e_2=\lambda e_1+(1-\lambda)e_2,
\quad
\psi_1 e_n=(1-\lambda)^{-1}e_n,
\quad
\psi_1 e_i=e_i,
\quad
3\le i\le n-1.
\]
Then
$T^d\cap H_\lambda^-=\phi_1T^d$,
$T^d\cap H_\lambda^+=\psi_1T^d$, and
$T^d\cap H_\lambda=\phi_1\widehat T_2^{\,d-1}$.
By \eqref{eq:simplex-cut} and the $\SL(n)$-covariance of $Z$, we obtain
\begin{equation}\label{eq:dissection-components}
\begin{aligned}
 &Z(sT^d)(e_{\alpha_1},\ldots,e_{\alpha_p})
 +Z(s\widehat T_2^{\,d-1})
   (\phi_1^t e_{\alpha_1},\ldots,\phi_1^t e_{\alpha_p})\\
 &\qquad=
 Z(sT^d)
   (\phi_1^t e_{\alpha_1},\ldots,\phi_1^t e_{\alpha_p})
 +Z(sT^d)
   (\psi_1^t e_{\alpha_1},\ldots,\psi_1^t e_{\alpha_p}),
\end{aligned}
\end{equation}
where $\alpha_1,\ldots,\alpha_p\in\{1,\ldots,n\}$. 

For $d=n$, define $\phi_2, \psi_2\in\operatorname{GL}(n)$
by
\[
\phi_2 e_1=\lambda e_1+(1-\lambda)e_2,
\quad
\phi_2 e_2=e_2,
\quad
\phi_2 e_i=e_i,
\quad
 3\le i\le n.
\]
and 
\[
\psi_2 e_1=e_1,
\quad
\psi_2 e_2=\lambda e_1+(1-\lambda)e_2,
\quad
\psi_2 e_i=e_i,
\quad
 3\le i\le n.
\]
It is clear that $T^n\cap H_\lambda^-=\phi_2T^n,
T^n\cap H_\lambda^+=\psi_2T^n,$ and $
T^n\cap H_\lambda=\phi_2\widehat T_2^{n-1}.$
Since $\lambda^{-\frac 1n}\phi_2$ and 
$(1-\lambda)^{-\frac 1n}\psi_2$ belong to $\SL(n)$,
we obtain
\begin{equation}\label{eq:dissection-full-components}
\begin{aligned}
 &Z(sT^n)(e_{\alpha_1},\ldots,e_{\alpha_p})+\lambda^{-\frac pn}
 Z(\lambda^{\frac1n}s\widehat T_2^{\,n-1})
 (\phi_2^t e_{\alpha_1},\ldots,\phi_2^t e_{\alpha_p})\\
 &=
 Z(\phi_2 sT^n)(e_{\alpha_1},\ldots,e_{\alpha_p})
 +Z(\psi_2 sT^n)(e_{\alpha_1},\ldots,e_{\alpha_p})\\
 &=
 \lambda^{-\frac pn}
 Z(\lambda^{\frac1n}sT^n)
 (\phi_2^t e_{\alpha_1},\ldots,\phi_2^t e_{\alpha_p})\\
 &\quad+
 (1-\lambda)^{-\frac pn}
 Z((1-\lambda)^{\frac1n}sT^n)
 (\psi_2^t e_{\alpha_1},\ldots,\psi_2^t e_{\alpha_p}),
\end{aligned}
\end{equation}
where 
$\alpha_1,\ldots,\alpha_p\in\{1,\ldots,n\}$.

The following lemmas show that $\SL(n)$-covariant tensor
valuations are uniquely determined by their values on
certain simplices. The proofs follow the arguments  in
\cite[Lemmas~11 and~12]{LiCovariantFunctions}; see also
\cite[Sections~2 and~4]{LudwigReitzner} for detailed
subdivision arguments.

\begin{lemma}\label{lem:simplex-det}
Let $Z$ and $Z'$ be $\SL(n)$-covariant tensor valuations
on $\Pno$.
If $Z(sT^d)=Z'(sT^d)$ for every $s>0$ and
$0\le d\le n$, then $Z(P)=Z'(P)$ for every $P\in\Pno$.
\end{lemma}

\begin{lemma}\label{lem:two-family}
Let $Z$ and $Z'$ be $\SL(n)$-covariant tensor valuations
on $\Pn$. If $Z(sT^d)=Z'(sT^d)$ for every $s>0$
and $0\le d\le n$, and
$Z(s\widetilde T^{d-1})=Z'(s\widetilde T^{d-1})$
for every $s>0$ and $1\le d\le n$, then
$Z(P)=Z'(P)$ for every $P\in\Pn$.
\end{lemma}

\subsection{Known classification results}
\label{sec:background}
Our proofs rely on the following classification results for
$\SL(n)$-invariant valuations of order $0$
by Ludwig and Reitzner \cite{LudwigReitzner}, and
for $\SL(n)$-covariant and contravariant valuations
of order $1$ by the first author and Ma \cite{ZengMaVector}
and Li, Ma, and Wang \cite{LiMaWangVector},
respectively. For higher orders, we make use of the classification of
 $\SL(n)$-covariant symmetric
tensor valuations due to
the first author and Cheng \cite{ZengSym}.

\begin{theorem}[{\cite{LudwigReitzner}}]
\label{thm:background-scalar}
Let $n\ge2$.
A map $Z:\Pno\to\R$ is an $\SL(n)$-invariant
valuation if and only if there exist constants
$c_0',c_0\in\R$ and a Cauchy function
$\eta:[0,\infty)\to\R$ such that
\[
 Z(P)
 =c_0'(-1)^{\dim P}\mathbbm{1}_{\relint P}(o)
  +c_0V_0(P)+\eta(V_n(P))
\]
for every $P\in\Pno$.
\end{theorem}

\begin{theorem}[{\cite{LudwigReitzner}}]
\label{thm:background-scalar-all}
Let $n\ge2$.
A map $Z:\Pn\to\R$ is an $\SL(n)$-invariant
valuation if and only if there exist constants
$c_0',c_0,\widetilde c_0\in\R$ and Cauchy functions
$\eta_1,\eta_2:[0,\infty)\to\R$ such that
\[
 Z(P)=
 c_0'(-1)^{\dim P}\mathbbm{1}_{\relint P}(o)
 +c_0V_0(P)+\widetilde c_0\mathbbm{1}_P(o)
 +\eta_1(V_n(P))+\eta_2(V_n([o,P]))
\]
for every $P\in\Pn$.
\end{theorem}

\begin{theorem}[{\cite{ZengMaVector}}]
\label{thm:background-covariant}
Let $n\ge3$.
A map $Z:\Pno\to\R^n$ is an $\SL(n)$-covariant
valuation if and only if there exists constant $c\in\R$
such that
\[
 Z(P)=cM^{1,0}(P)
\]
for every $P\in\Pno$.
\end{theorem}

\begin{theorem}[{\cite{LiMaWangVector}}]
\label{thm:background-contravariant}
Let $n\ge3$.
A map $Z:\Pno\to\R^n$ is an $\SL(n)$-contravariant
valuation if and only if there exists a Cauchy function
$\zeta:[0,\infty)\to\R$ such that
\[
 Z(P)=M_\zeta^{0,1}(P)
\]
for every $P\in\Pno$.
\end{theorem}

\begin{theorem}[{\cite{ZengSym}}]
\label{thm:background-symmetric}
Let $n\ge3$ and $p\ge1$ be integers.
A map $Z:\Pno\to\Sym^p(\R^n)$ is an
$\SL(n)$-covariant valuation if and only if
there exists constant $c\in\R$ such that
\[
 Z(P)=cM^{p,0}(P)
\]
for every $P\in\Pno$.
\end{theorem}

\section{Valuations and covariances}\label{Valuations and covariance}
The map $L:\R^n\to\Alt^{n-1}(\R^n)$ defined by
$L(y)=y^\times$ is a linear isomorphism.
Indeed, $L$ is linear by the multilinearity of the determinant.
Since $L(y)=0$ implies $y=0$ and
$\dim\operatorname{Alt}^{n-1}(\mathbb{R}^n)=n$, $L$ is bijective.

Moreover, for all $y\in\R^n$ and
$\phi\in\SL^\pm(n),$ 
\begin{equation}\label{eq:cross-transform}
 (\phi^{-t}\cdot y)^\times
 =
 (\det\phi)\phi\cdot y^\times.
\end{equation}
By Lemma~3.1 and the proof of Lemma~3.2
 in \cite{LiMaWangVector}, the map
$M_\zeta^{0,1}:\Pn\to\R^n$
is a simple $\SL^\pm(n)$-contravariant valuation
satisfying
\[
 M_\zeta^{0,1}(\phi P)
 =
 \phi^{-t}\cdot
 M_\zeta^{0,1}(P)
\]
for every $P\in\Pn$ and $\phi\in\SL^\pm(n)$.
Combining this identity with \eqref{eq:cross-transform}, we obtain
\[
 \bigl(M_\zeta^{0,1}(\phi P)\bigr)^\times=
 \bigl(\phi^{-t} \cdot M_\zeta^{0,1}(P)\bigr)^\times=
 (\det\phi)\,\phi\cdot
 \bigl(M_\zeta^{0,1}(P)\bigr)^\times
\]
for every $P\in\Pn$ and $\phi\in\SL^\pm(n)$.
Thus, by the linearity of $L$, the map
$P\mapsto L(M_\zeta^{0,1}(P))$ is a simple valuation
in $\operatorname{TVal}_1(\Pn;(\R^n)^{\otimes(n-1)})$.


For $p=n$, we have the following lemma.

\begin{lemma}\label{lem:Bvaluation}
The map
\[
 P\longmapsto
 \sum_{u\in \mathcal{N}_o(P)}
 m_n(F(P,u))\otimes u^\times
\]
belongs to
$\operatorname{TVal}_1
\bigl(\Pn;(\R^n)^{\otimes n}\bigr)$
and is simple.
\end{lemma}

\begin{proof}
We first establish the valuation property.
By \cite[Lemma~3.2]{LiMa}, the map
$P\mapsto\sum\limits_{u\in \mathcal{N}_o(P)}
m_n^\times(F(P,u))\otimes u$
is a valuation.
Since $L$ is a linear isomorphism, the tensor product
$L^{-1}\otimes L$ defines a linear map
\[
 \begin{aligned}
 \Alt^{n-1}(\R^n)\otimes\R^n
 &\longrightarrow
 \R^n\otimes\Alt^{n-1}(\R^n),\\
 a^\times\otimes b
 &\longmapsto a\otimes b^\times,
 \end{aligned}
\]
where $a,b\in\R^n$.
By linearity of $L^{-1}\otimes L$,
\[
\begin{aligned}
(L^{-1}\otimes L)\left(
 \sum_{u\in\mathcal{N}_o(P)}
 m_n^\times(F(P,u))\otimes u
 \right)
&=\sum_{u\in\mathcal N_o(P)}
L^{-1}\big(m_n^\times(F(P,u))\big)\otimes L(u)\\
&=\sum_{u\in\mathcal N_o(P)}
m_n(F(P,u))\otimes u^\times.
\end{aligned}
\]
Hence the map
$P\mapsto\sum\limits_{u\in\mathcal{N}_o(P)}
m_n(F(P,u))\otimes u^\times$
is also a valuation.

 We next prove the
$\SL^\pm(n)$-$1$-covariance.
Let $\phi\in\SL^\pm(n)$.
For $u\in \mathcal{N}_o(P)$, set
$ v=\frac{\phi^{-t}u}{\|\phi^{-t}u\|}$.
By \cite[Lemma~3.1]{LiMa},
we have $F(\phi P,v)=\phi F(P,u)$ and
$h_{\phi P}(v)=\frac{h_P(u)}{\|\phi^{-t}u\|}$.
Hence, the map $u\mapsto v$ is a bijection from
$\mathcal{N}_o(P)$ onto $\mathcal{N}_o(\phi P)$.
By \eqref{eq:cross-transform},
\[
m_n(F(\phi P,v))
=\|\phi^{-t}u\|\,\phi m_n(F(P,u)),
\qquad
v^\times
=\frac{\det\phi}{\|\phi^{-t}u\|}
\,\phi\cdot u^\times.
\]
Thus,
\[
 m_n(F(\phi P,v))\otimes v^\times
 =(\det\phi)\bigl(\phi m_n(F(P,u))
 \otimes \phi\cdot u^\times\bigr)
 =(\det\phi)\,\phi\cdot
 \bigl(m_n(F(P,u))\otimes u^\times\bigr).
\]
Summing over $u\in \mathcal{N}_o(P)$ proves the required
$\SL^\pm(n)$-$1$-covariance.

It remains to prove simplicity.
If $\dim P\le n-2$, or if $\dim P=n-1$
and $o\in\aff P$, then $\mathcal{N}_o(P)=\varnothing$.
Hence the map vanishes in these cases.
Now suppose  that $\dim P=n-1$ and $o\notin\aff P$.
Let $\nu$ be a unit normal to $\aff P$.
Then $\mathcal{N}_o(P)=\{\nu,-\nu\}$ and
$F(P,\nu)=F(P,-\nu)=P$.
It follows that
\[
 \sum_{u\in \mathcal{N}_o(P)}
 m_n(F(P,u))\otimes u^\times=
 m_n(P)\otimes
 \bigl(\nu^\times+(-\nu)^\times\bigr)=0.
\]
Thus the map vanishes on every polytope of dimension less than \(n\), and is therefore simple. 
\end{proof}

\begin{remark}
For $\tau\in S_n$, define
\[
Z_\tau(P):=\tau\left(
\sum_{u\in\mathcal N_o(P)}
m_n(F(P,u))\otimes u^\times
\right).
\]
By Lemma~\ref{lem:Bvaluation} and the linearity of $\tau$, $Z_\tau$ is a simple
valuation. Moreover, by Lemma~\ref{lem:Bvaluation} and
\eqref{eq:permutation-commute},
\[
\begin{aligned}
Z_\tau(\phi P)
&=\tau\left(
 \sum_{v\in N_o(\phi P)}
 m_n(F(\phi P,v))\otimes v^\times
 \right)\\
&=(\det\phi)\,\tau\left(
\phi\cdot\left(
\sum_{u\in\mathcal N_o(P)}
m_n(F(P,u))\otimes u^\times
\right)\right)\\
&=(\det\phi)\,\phi\cdot Z_\tau(P)
\end{aligned}
\]
for all $P\in\mathcal P^n$ and $\phi\in\mathrm{SL}^{\pm}(n)$.
Hence $Z_\tau\in\operatorname{TVal}_1
\big(\mathcal P^n;(\mathbb R^n)^{\otimes n}\big)$.
\end{remark}

\begin{proof}[Proof of Theorem~\ref{thm:B-relation}]
Let \(a,b,x_1,\ldots,x_n\in\mathbb R^n\) be column vectors. Consider the following \((n+1)\times(n+1)\) matrix
\[
\begin{pmatrix}
x_1 & \cdots & x_n & b\\
\langle a,x_1\rangle & \cdots &
\langle a,x_n\rangle & \langle a,b\rangle
\end{pmatrix}.
\]
Since the last row  is a linear combination of the
preceding $n$ rows, the determinant vanishes. 
Expanding along the last row yields
\[
\sum_{k=1}^n(-1)^{n-k}\langle a,x_k\rangle
\det(x_1,\ldots,\widehat{x_k},\ldots,x_n,b)
=\langle a,b\rangle\det(x_1,\ldots,x_n).
\]
Equivalently,
\begin{equation}\label{eq:facet-tensor-identity}
\sum_{k=1}^n(-1)^{n-k}
\tau_k(a\otimes b^\times)
=\langle a,b\rangle\mathcal E.
\end{equation}
If $\dim P<n$, both sides of
\eqref{eq:B-relation} vanish by Lemma ~\ref{lem:Bvaluation} and the fact that  \(V_n(P)=0\).
Thus, it suffices to consider the case \(\dim P=n\). Let $\nu_P$ denote the outer unit normal to $P$, 
defined $\mathcal H^{n-1}$-almost everywhere on $\partial P$.
Since $\langle x,u\rangle=h_P(u)$ for $x\in F(P,u)$ and
$h_P(u)=0$ for $u\in\mathcal N(P)\setminus\mathcal N_o(P)$,
the divergence theorem applied to the vector field $X(x)=x$ yields
\begin{equation}\label{eq:facet-moment-integral}
\begin{aligned}
\sum_{u\in\mathcal N_o(P)}
\langle m_n(F(P,u)),u\rangle
&=\sum_{u\in\mathcal N_o(P)}
h_P(u)\mathcal H^{n-1}(F(P,u))\\
&=\sum_{u\in\mathcal N(P)}
h_P(u)\mathcal H^{n-1}(F(P,u))\\
&=\int_{\partial P}\langle x,\nu_P(x)\rangle
\,d\mathcal H^{n-1}(x)\\
&=\int_P\operatorname{div}X(x)\,dx\\
&=nV_n(P).
\end{aligned}
\end{equation}
Combining \eqref{eq:facet-tensor-identity} and \eqref{eq:facet-moment-integral}, we obtain
\[
\begin{aligned}
&\sum_{k=1}^n(-1)^{n-k}\tau_k
\left(
\sum_{u\in\ \mathcal{N}_o(P)}
m_n(F(P,u))\otimes u^\times
\right)\\
&=\sum_{u\in\ \mathcal{N}_o(P)}
\langle m_n(F(P,u)),u\rangle\,\mathcal E\\
&=nV_n(P)\mathcal E,
\end{aligned}
\]
which proves \eqref{eq:B-relation}.

\end{proof}

\section{The case \texorpdfstring{$n=p=2$}{n =p = 2}}
\label{sec:n2}

This section is devoted to the proof of Theorem~\ref{thm:planar}.
By Lemma~\ref{lem:simplex-det}, it suffices to determine
$Z(sT^d)$ for $s>0$ and $d=0,1,2$.
Under the identification $x\otimes y=xy^t$, the natural
action of $\SL(2)$ on $(\R^2)^{\otimes2}$ corresponds
to the matrix action $X\mapsto\phi X\phi^t$
for $\phi\in\SL(2)$.
Thus the $\SL(2)$-covariant tensor valuations considered
here coincide with the $\SL(2)$-equivariant matrix-valued
valuations studied by Wang \cite{Wang}.
The authors are grateful to Li and Ma for their observation in \cite[Section~4]{LiMa} that the classifications by the first author and Zhou \cite[Theorem~3]{ZengZhouMatrix} and by Wang \cite[Theorem~1.3]{Wang} both require an additional term.
This omission does not affect the following results
of Wang \cite{Wang}, which are stated in our notation.


\begin{lemma}[{\cite[Lemma~3.1]{Wang}}]
\label{lem:planar-origin}
If $Z:\Ptwoo\to(\R^2)^{\otimes2}$ is an
$\SL(2)$-covariant valuation, then there exists constant $d_0\in\R$
such that
\[
 Z(\{o\})=d_0\mathcal E.
\]
\end{lemma}

\begin{lemma}[{\cite[Corollary~3.1]{Wang}}]
\label{cor:planar-segment}
If $Z:\Ptwoo\to(\R^2)^{\otimes2}$ is an
$\SL(2)$-covariant valuation, then there exist constants $d_1,d_2\in\R$
such that
\[
 Z(sT^1)=d_1\mathbb E(sT^1)+d_2\mathcal E
        =2d_1s^2e_1^{\otimes2}+d_2\mathcal E
\]
for every $s>0$.
\end{lemma}

\begin{lemma}[{\cite[Corollary~3.2]{Wang}}]
\label{cor:planar-triangle}
Let $Z:\Ptwoo\to(\R^2)^{\otimes2}$ be an
$\SL(2)$-covariant valuation, then there exist constants $d_1,d_2,d_3,d_4\in\R$
and Cauchy functions $\alpha,\beta:[0,\infty)\to\R$ such that
\[
\begin{aligned}
 Z(sT^2)={}&d_3M^{2,0}(sT^2)
 +d_1s^2(e_1^{\otimes2}+e_2^{\otimes2})
 +\frac{\alpha(s^2)}{s^2}(e_1-e_2)^{\otimes2}\\
 &+d_4s^2(e_1^{\otimes2}-e_2^{\otimes2})
 +\bigl(d_2+\beta(s^2)\bigr)\mathcal E
\end{aligned}
\]
for every $s>0$.
\end{lemma}

\begin{proof}[Proof of Theorem~\ref{thm:planar}]
The map $M^{2,0}$ is an $\SL(2)$-covariant valuation,
as is $\mathbb E$ by \cite[Lemma~2.5]{Wang}.
By \cite[Theorem~3.3]{LiMa}, the map
\[
P\longmapsto\sum_{u\in\mathcal N_o(P)}
\frac{\zeta(V(P,u))}{h_P(u)^2}u^{\otimes 2}
\]
is an $\mathrm{SL}(2)$-contravariant valuation. Composing this valuation with the linear map
\[
\begin{aligned}
L\otimes L:(\mathbb{R}^2)^{\otimes 2}
&\longrightarrow(\mathbb{R}^2)^{\otimes 2},\\
x\otimes y&\longmapsto x^\times\otimes y^\times,
\end{aligned}
\]
yields the valuation
\[
P\longmapsto\sum_{u\in\mathcal N_o(P)}
\frac{\zeta(V(P,u))}{h_P(u)^2}(u^\times)^{\otimes 2}.
\] 
By \eqref{eq:cross-transform}, for $P\in\mathcal P_o^2$
and $\phi\in\mathrm{SL}(2)$, we have
\[
\begin{aligned}
&\sum_{v\in\mathcal N_o(\phi P)}
\frac{\zeta(V(\phi P,v))}{h_{\phi P}(v)^2}
(v^\times)^{\otimes 2}\\
&\quad=(L\otimes L)\left(
\sum_{v\in\mathcal N_o(\phi P)}
\frac{\zeta(V(\phi P,v))}{h_{\phi P}(v)^2}
v^{\otimes 2}\right)\\
&\quad=(L\otimes L)\left(
\phi^{-t}\cdot\sum_{u\in\mathcal N_o(P)}
\frac{\zeta(V(P,u))}{h_P(u)^2}
u^{\otimes 2}\right)\\
&\quad=\sum_{u\in\mathcal N_o(P)}
\frac{\zeta(V(P,u))}{h_P(u)^2}
\big((\phi^{-t}u)^\times\big)^{\otimes 2}\\
&\quad=\phi\cdot\sum_{u\in\mathcal N_o(P)}
\frac{\zeta(V(P,u))}{h_P(u)^2}
(u^\times)^{\otimes 2}.
\end{aligned}
\]
Hence this valuation is $\mathrm{SL}(2)$-covariant.
The ``if'' part now follows from Lemma~\ref{lem:Bvaluation},
Theorem~\ref{thm:background-scalar}, and the fact that
$P\mapsto f(P)\mathcal E$ is an $\SL(2)$-covariant
tensor valuation for every $\SL(2)$-invariant valuation
$f$ (see Section~\ref{Levi-Civita tensor}).

Conversely, let $Z:\Ptwoo\to(\R^2)^{\otimes2}$ be an
$\SL(2)$-covariant valuation.
With the constants and Cauchy functions in
Lemmas~\ref{lem:planar-origin}--\ref{cor:planar-triangle},
set
\[
 c=d_3,\qquad b=d_1,\qquad c_1=2d_4,\qquad
 c_0=d_2,\qquad c_0'=d_0-d_2
\]
and
\[
 \zeta(t)=2\alpha(t),\qquad
 \eta(t)=2\beta(t)+2d_4t,\qquad t\ge0.
\]
Then $\zeta$ and $\eta$ are Cauchy functions.
Denote by $\widetilde Z$ the right-hand side of
\eqref{eq:planar} with these choices.
By the ``if'' part, $\widetilde Z$ is an
$\SL(2)$-covariant valuation.
A direct calculation gives
\[
\begin{aligned}
 \widetilde Z(\{o\})
 &=(c_0'+c_0)\mathcal E
 =d_0\mathcal E=Z(\{o\}),\\
 \widetilde Z(sT^1)
 &=2bs^2e_1^{\otimes2}+c_0\mathcal E
 =2d_1s^2e_1^{\otimes2}+d_2\mathcal E
 =Z(sT^1)
\end{aligned}
\]
for every $s>0$.
For $sT^2=[o,se_1,se_2]$, we have
$\mathcal N_o(sT^2)=\{u\}$, where
$u=\frac{e_1+e_2}{\sqrt{2}}$, and
\[
 h_{sT^2}(u)=\frac{s}{\sqrt{2}},\qquad
 V(sT^2,u)=V_2(sT^2)=\frac{s^2}{2},\qquad
 m_2(F(sT^2,u))=\frac{s^2}{\sqrt{2}}(e_1+e_2).
\]
Since $u^\times=\frac{e_1-e_2}{\sqrt{2}}$, it follows that
\[
\begin{aligned}
 \frac{\zeta(V(sT^2,u))}{h_{sT^2}(u)^2}
 (u^\times)^{\otimes2}
 &=\frac{1}{s^2}\zeta\left(\frac{s^2}{2}\right)
 (e_1-e_2)^{\otimes2},\\
 m_2(F(sT^2,u))\otimes u^\times
 &=\frac{s^2}{2}
 (e_1^{\otimes2}-e_2^{\otimes2}-\mathcal E).
\end{aligned}
\]
Consequently, by the additivity of $\alpha$ and $\beta$,
\[
\begin{aligned}
 \widetilde Z(sT^2)
 ={}&cM^{2,0}(sT^2)
 +bs^2(e_1^{\otimes2}+e_2^{\otimes2})
 +\frac{1}{s^2}\zeta\left(\frac{s^2}{2}\right)
 (e_1-e_2)^{\otimes2}\\
 &+\frac{c_1s^2}{2}
 (e_1^{\otimes2}-e_2^{\otimes2})
 +\left(c_0+\eta\left(\frac{s^2}{2}\right)
 -\frac{c_1s^2}{2}\right)\mathcal E\\
 ={}&d_3M^{2,0}(sT^2)
 +d_1s^2(e_1^{\otimes2}+e_2^{\otimes2})
 +\frac{\alpha(s^2)}{s^2}(e_1-e_2)^{\otimes2}\\
 &+d_4s^2(e_1^{\otimes2}-e_2^{\otimes2})
 +(d_2+\beta(s^2))\mathcal E\\
 ={}&Z(sT^2)
\end{aligned}
\]
for every $s>0$.
Hence $\widetilde Z=Z$ on $\Ptwoo$
by Lemma~\ref{lem:simplex-det}.
\end{proof}

\section{The case \texorpdfstring{$n\ge3$}{n >= 3}}
\label{sec:n3}
\subsection{The case \texorpdfstring{$n=3$}{n = 3}}
\begin{lemma}\label{prop:n3p2}
Let $Z\in\operatorname{TVal}
\bigl(\mathcal P_o^3;(\R^3)^{\otimes2}\bigr)$.
Then there exist a constant $c\in\R$ and a Cauchy function
$\zeta:[0,\infty)\to\R$ such that
\[
 Z(P)
 =
 cM^{2,0}(P)
 +\bigl(M_\zeta^{0,1}(P)\bigr)^\times
\]
for every $P\in\mathcal P_o^3$.
\end{lemma}
\begin{proof}
Since \(Z\) takes values in \((\mathbb R^3)^{\otimes 2}\), 
it admits the decomposition $Z=\Sym Z+\Alt Z$.
Both $\Sym Z$ and $\Alt Z$ are
$\SL(3)$-covariant valuations.
By Theorem~\ref{thm:background-symmetric}, there exists
$c\in\R$ such that
$\Sym Z(P)=cM^{2,0}(P)$
for every $P\in\mathcal P_o^3$.

Recall that $L:\R^3\to\Alt^2(\R^3)$ defined by
$L(y)=y^\times$ is a linear isomorphism.
Define $W:\mathcal P_o^3\to\R^3$ by
\[
 W(P)=L^{-1}(\Alt Z(P)).
\]
By the linearity of $L^{-1}$ and $\Alt$, the map $W$
is a valuation.
By the $\SL(3)$-covariance of $\Alt Z$ and
\eqref{eq:cross-transform}, we have
\[
 (W(\phi P))^\times
 =\Alt Z(\phi P)
 =\phi\cdot\Alt Z(P)
 =\phi\cdot(W(P))^\times
 =\bigl(\phi^{-t}\cdot W(P)\bigr)^\times
\]
for every $P\in\mathcal P_o^3$ and $\phi\in\SL(3)$.
The injectivity of $L$ implies that
\[
 W(\phi P)=\phi^{-t}\cdot W(P).
\]
Hence $W$ is an $\SL(3)$-contravariant valuation.
By Theorem~\ref{thm:background-contravariant},
there exists a Cauchy function
$\zeta:[0,\infty)\to\R$ such that
$W=M_\zeta^{0,1}$ for every $P\in\mathcal P_o^3.$
It follows that
\[
 \Alt Z(P)
 =
 (W(P))^\times
 =
 \bigl(M_\zeta^{0,1}(P)\bigr)^\times.
\]
Thus
\[
 Z(P)
 =
 \Sym Z(P)+\Alt Z(P)
 =
 cM^{2,0}(P)
 +\bigl(M_\zeta^{0,1}(P)\bigr)^\times
\]
for every $P\in\mathcal P_o^3.$
\end{proof}


\begin{lemma}\label{lem:n3-boundary}
Let $Z\in\operatorname{TVal}
(\mathcal P_o^3;(\R^3)^{\otimes3})$.
Then there exist constants $c_0,c_0'\in\R$ such that
\[
 Z(P)=
 \bigl(c_0'(-1)^{\dim P}\mathbbm{1}_{\relint P}(o)
       +c_0V_0(P)\bigr)\mathcal E
\]
for every $P\in\mathcal P_o^3$ with $\dim P<3$.
\end{lemma}

\begin{proof}
Let $W:\mathcal P_o^3\to(\R^3)^{\otimes3}$ be given by
$W(P)=Z(P)-\Alt Z(P)$.
Then $W$ is an $\SL(3)$-covariant valuation.
Since $\Alt$ is a linear projection onto $\Alt^3(\R^3)$,
we have
\[
 \Alt W(P)
 =\Alt Z(P)-\Alt(\Alt Z(P))
 =0
\]
for every $P\in\mathcal P_o^3$.
Moreover, by
 Theorem~\ref{thm:background-symmetric},
 $\Sym W=\Sym Z=cM^{3,0}$ for some $c\in\R$.
Since $M^{3,0}$ is simple, we have
\begin{equation}\label{eq:n3-sym-zero}
\Sym W(P)=0
\end{equation}
for every $P\in\mathcal P_o^3$ with $\dim P<3$.
We next show that $W$ is simple.

First, consider $W(\{o\})$.
For $r_1,r_2,r_3>0$ with $r_1r_2r_3=1$,
define $\phi\in\SL(3)$ by
\[
\phi e_j:=r_je_j,\qquad 1\le j\le3.
\]
Since $\phi\{o\}=\{o\}$ and $\phi^te_j=r_je_j$
for $1\le j\le3$, the $\SL(3)$-covariance of $W$ yields
\[
\begin{aligned}
 W(\{o\})_{ijk}
 &=W(\{o\})(e_i,e_j,e_k)=W(\phi\{o\})(e_i,e_j,e_k)\\
 &=W(\{o\})(\phi^te_i,\phi^te_j,\phi^te_k)=W(\{o\})(r_ie_i,r_je_j,r_ke_k)\\
 &=r_ir_jr_kW(\{o\})_{ijk}=r_1^{\gamma_1}r_2^{\gamma_2}r_3^{\gamma_3}
 W(\{o\})_{ijk},
\end{aligned}
\]
where $\gamma_\ell$ denotes the number of
occurrences of $\ell$ in $(i,j,k)$
for $i,j,k\in\{1,2,3\}$.
If $W(\{o\})_{ijk}\ne0$, then
\[
 r_1^{\gamma_1-\gamma_3}r_2^{\gamma_2-\gamma_3}=1
\]
for all $r_1,r_2>0$, since $r_3=(r_1r_2)^{-1}$.
Hence $\gamma_1=\gamma_2=\gamma_3$, and
$\gamma_1+\gamma_2+\gamma_3=3$ implies that
$\gamma_1=\gamma_2=\gamma_3=1$.
Thus $W(\{o\})_{ijk}=0$ unless $i,j,k$ are pairwise distinct.
Set $c_0=W(\{o\})_{123}$.
For pairwise distinct $i,j,k\in\{1,2,3\}$,
define $\psi$ by
\[
 \psi e_1=\mathcal E_{ijk}e_i,\qquad
 \psi e_2=e_j,\qquad
 \psi e_3=e_k.
\]
Since $\det\psi=\mathcal E_{ijk}^2=1$, we have
$\psi\in\SL(3)$.
Moreover, $\psi$ is orthogonal, so that
\[
 \psi^te_i=\mathcal E_{ijk}e_1,\qquad
 \psi^te_j=e_2,\qquad
 \psi^te_k=e_3.
\]
By the $\SL(3)$-covariance of $W$, we obtain
\[
\begin{aligned}
 W(\{o\})_{ijk}
 &=W(\psi\{o\})(e_i,e_j,e_k)=W(\{o\})(\psi^te_i,\psi^te_j,\psi^te_k)\\
 &=W(\{o\})(\mathcal E_{ijk}e_1,e_2,e_3)=\mathcal E_{ijk}W(\{o\})_{123}.
\end{aligned}
\]
Thus $W(\{o\})=c_0\mathcal E$.
Since $\Alt W=0$ and $\Alt\mathcal E=\mathcal E$, we have $c_0=0$ 
and hence $W(\{o\})=0$.

Next, let $s>0$. Taking $r_1=1$, $r_2=t$, and
$r_3=t^{-1}$ for $t>0$, we have
\[
 \phi e_1=\phi^te_1=e_1,\qquad
 \phi e_2=\phi^te_2=te_2,\qquad
 \phi e_3=\phi^te_3=t^{-1}e_3.
\]
By the $\SL(3)$-covariance of $W$, we obtain
\[
\begin{aligned}
 W(sT^1)_{ijk}
 &=W(\phi(sT^1))(e_i,e_j,e_k)=W((sT^1))(e_i,e_j,e_k)\\
  &=W(sT^1)(\phi^te_i,\phi^te_j,\phi^te_k)=W(sT^1)(r_ie_i,r_je_j,r_ke_k)\\
   &=r_1^{\gamma_1}r_2^{\gamma_2}r_3^{\gamma_3}
 W(sT^1)_{ijk}=t^{\gamma_2-\gamma_3}W(sT^1)_{ijk}.
\end{aligned}
\]
Since $t>0$ is arbitrary,
$\gamma_2=\gamma_3$ whenever
$W(sT^1)_{ijk}\ne0$.
Since $\gamma_1+\gamma_2+\gamma_3=3$,
we have
\[
(\gamma_1,\gamma_2,\gamma_3)
=(3,0,0)\quad\text{or}\quad(1,1,1).
\]
By \eqref{eq:n3-sym-zero},
$W(sT^1)_{111}=0$.
For $t\in\R$, we have $(I+tE_{12})(sT^1)=sT^1$ and
\[
 (I+tE_{12})^te_1=e_1+te_2,\qquad
 (I+tE_{12})^te_2=e_2,\qquad
 (I+tE_{12})^te_3=e_3.
\]
By the $\SL(3)$-covariance of $W$, we obtain
\[
\begin{aligned}
 W(sT^1)_{113}
 &=W((I+tE_{12})(sT^1))(e_1,e_1,e_3)\\
 &=W(sT^1)(e_1+te_2,e_1+te_2,e_3)\\
 &=W(sT^1)_{113}
 +t\bigl(W(sT^1)_{213}+W(sT^1)_{123}\bigr)
 +t^2W(sT^1)_{223}.
\end{aligned}
\]
Comparing the coefficients of $t$ gives
\[
 W(sT^1)_{213}+W(sT^1)_{123}=0.
\]
Similarly, considering the components $131$ and $311$
for $I+tE_{12}$ and the components $112$, $121$, and $211$
for $I+tE_{13}$, we obtain
\[
\begin{aligned}
 W(sT^1)_{231}+W(sT^1)_{132}&=0,\\
 W(sT^1)_{321}+W(sT^1)_{312}&=0,\\
 W(sT^1)_{312}+W(sT^1)_{132}&=0,\\
 W(sT^1)_{321}+W(sT^1)_{123}&=0,\\
 W(sT^1)_{231}+W(sT^1)_{213}&=0.
\end{aligned}
\]
Set $c_s=W(sT^1)_{123}$.
The preceding relations yield $W(sT^1)=c_s\mathcal E$.
Since $\Alt W=0$ and $\Alt\mathcal E=\mathcal E$, we obtain $c_s=0$,
and hence $W(sT^1)=0$ for every $s>0$.

We now consider $W(sT^2)$ for $s>0$.
Since $(I+tE_{i3})(sT^2)=sT^2$ for every
$i\in\{1,2\}$ and $t\in\R$, the $\SL(3)$-covariance
of $W$ yields
\begin{equation}\label{eq:n3-face-shear}
 W(sT^2)=(I+tE_{i3})\cdot W(sT^2).
\end{equation}
Let $\alpha=(\alpha_1,\alpha_2,\alpha_3)$ contain $3$.
If its entries are not pairwise distinct, choose
$i\in\{1,2\}$ that does not occur in $\alpha$.
Let $\beta$ be obtained from $\alpha$ by replacing
one occurrence of $3$ with $i$.
Then $i$ occurs exactly once in $\beta$.
Since
\[
 (I+tE_{i3})^te_i=e_i+te_3,\qquad
 (I+tE_{i3})^te_j=e_j\quad\text{for }j\ne i,
\]
it follows from \eqref{eq:n3-face-shear} and
the multilinearity of $W(sT^2)$ that
\[
 W(sT^2)_\beta
 =W(sT^2)\bigl((I+tE_{i3})^te_{\beta_1},
 (I+tE_{i3})^te_{\beta_2},
 (I+tE_{i3})^te_{\beta_3}\bigr)
 =W(sT^2)_\beta+tW(sT^2)_\alpha.
\]
Hence $W(sT^2)_\alpha=0$.
Since $t\in\R$ is arbitrary, we obtain
$W(sT^2)_\alpha=0$.
It remains to consider the case where
$\alpha_1,\alpha_2,\alpha_3$ are pairwise distinct.
Taking $i=2$ in \eqref{eq:n3-face-shear} and considering
the component $122$, we obtain
\[
\begin{aligned}
 W(sT^2)_{122}
 &=W(sT^2)(e_1,e_2+te_3,e_2+te_3)\\
 &=W(sT^2)_{122}
 +t\bigl(W(sT^2)_{132}+W(sT^2)_{123}\bigr)
 +t^2W(sT^2)_{133}.
\end{aligned}
\]
Comparing the coefficients of $t$ gives
\[
 W(sT^2)_{123}=-W(sT^2)_{132}.
\]
Arguing similarly for the components $212$ and $221$
with $i=2$ and the components $112$, $121$, and $211$
with $i=1$, we obtain
\[
 W(sT^2)_{123}
 =-W(sT^2)_{132}
 =-W(sT^2)_{213}
 =W(sT^2)_{231}
 =W(sT^2)_{312}
 =-W(sT^2)_{321}.
\]
Since $\Alt W=0$, these components vanish.
Hence $W(sT^2)\in
\operatorname{span}\{e_1,e_2\}^{\otimes3}$.
By \eqref{eq:n3-sym-zero}, we have
\[
 W(sT^2)_{111}=W(sT^2)_{222}=0.
\]
Let $\rho\in\SL(3)$ be given by
\[
 \rho e_1=e_2,\qquad
 \rho e_2=e_1,\qquad
 \rho e_3=-e_3.
\]
Since $\rho(sT^2)=sT^2$ and $\rho^t=\rho$,
the $\SL(3)$-covariance of $W$ yields
\[
 W(sT^2)_{122}
 =W(sT^2)(\rho^te_1,\rho^te_2,\rho^te_2)
 =W(sT^2)(e_2,e_1,e_1)
 =W(sT^2)_{211}.
\]
Similarly, $W(sT^2)_{121}=W(sT^2)_{212}$ and
$W(sT^2)_{112}=W(sT^2)_{221}$.
By \eqref{eq:n3-sym-zero}, we have
\[
 0=(\Sym W(sT^2))_{122}
 =\frac13\bigl(W(sT^2)_{122}
 +W(sT^2)_{212}+W(sT^2)_{221}\bigr).
\]
Since $W(sT^1)=0$, \eqref{eq:dissection-components}
with $d=2$ and $\lambda=\frac12$ yields
\begin{equation}\label{eq:n3-face-dissection}
 W(sT^2)=\phi_1\cdot W(sT^2)
 +\psi_1\cdot W(sT^2).
\end{equation}
Taking the $(1,1,2)$ component of
\eqref{eq:n3-face-dissection}, we obtain
\[
 W(sT^2)_{112}
 =\frac14\bigl(W(sT^2)_{122}
 +W(sT^2)_{212}+3W(sT^2)_{112}\bigr)
 =\frac12 W(sT^2)_{112}.
\]
Hence $W(sT^2)_{112}=0$.
Similarly, considering the $(1,2,1)$ and $(2,1,1)$
components of \eqref{eq:n3-face-dissection}, we obtain
$W(sT^2)_{121}=W(sT^2)_{211}=0$.
Thus $W(sT^2)=0$ for every $s>0$.
Arguing as in the proof of Lemma~\ref{lem:simplex-det},
we obtain $W(P)=0$ for every $P\in\mathcal P_o^3$
with $\dim P<3$.

Finally, since $\Alt^n(\R^n)=\operatorname{span}\{\mathcal E\}$
and $\mathcal E$ is $\SL(3)$-invariant,
Theorem~\ref{thm:background-scalar} yields
constants $c_0',c_0\in\R$ such that
\[
Z(P)=\Alt Z(P)=
\left(
c_0'(-1)^{\dim P}\mathbbm{1}_{\relint P}(o)
+c_0V_0(P)
\right)\mathcal E
\]
for every $P\in\mathcal P_o^3$ with $\dim P<3$.
\end{proof}

\begin{lemma}\label{lem:n3-simple}
Let $Z\in\operatorname{TVal}
(\mathcal P_o^3;(\R^3)^{\otimes3})$ be simple.
Then there exist constants $c,c_1,c_2\in\R$ and a
Cauchy function $\eta:[0,\infty)\to\R$ such that
\[
Z(P)=cM^{3,0}(P)
+\sum_{k=1}^{2}c_k\tau_k\left(
\sum_{u\in \mathcal{N}_o(P)}
m_3(F(P,u))\otimes u^\times
\right)
+\eta(V_3(P))\mathcal E
\]
for every $P\in\mathcal P_o^3$.
\end{lemma}

\begin{proof}
Write $Z=Z^0+Z^1$, where both components are simple.

First, we determine $Z^0(sT^3)$.
Let $W=Z^0-\Sym Z^0$, which is a simple valuation in
$\operatorname{TVal}_0(\mathcal P_o^3;(\R^3)^{\otimes3})$.
Since $\Sym$ is a linear projection onto $\Sym^3(\R^3)$,
we have
\[
 \Sym W(P)
 =\Sym Z^0(P)-\Sym(\Sym Z^0(P))
 =0
\]
for every $P\in\mathcal P_o^3$.
By Theorem~\ref{thm:background-symmetric},
$\Sym Z^0=cM^{3,0}$ for some $c\in\R$.
It suffices to show that $W(sT^3)=0$ for every $s>0$.
By the $\SL^\pm(3)$-$0$-covariance of $W$,
\[
W(sT^3)_{\pi(i)\pi(j)\pi(k)}
=W(sT^3)_{ijk}
\]
for every $\pi\in S_3$.
If $i,j,k$ are all equal or pairwise distinct, then
\[
 (\Sym W(sT^3))_{ijk}
 =\frac{1}{3!}\sum_{\tau\in S_3}
 (\tau W(sT^3))_{ijk}
 =\frac{1}{3!}\sum_{\tau\in S_3}W(sT^3)_{ijk}
 =W(sT^3)_{ijk}=0.
\]
Applying \eqref{eq:dissection-full-components} with
$\lambda=\frac12$, we obtain
\[
 W(sT^3)
 =2\phi_2\cdot W(2^{-\frac13}sT^3)
 +2\psi_2\cdot W(2^{-\frac13}sT^3).
\]
Since
\[
\begin{aligned}
 \phi_2^te_1&=\frac12e_1,&
 \phi_2^te_2&=\frac12e_1+e_2,&
 \phi_2^te_3&=e_3,\\
 \psi_2^te_1&=e_1+\frac12e_2,&
 \psi_2^te_2&=\frac12e_2,&
 \psi_2^te_3&=e_3,
\end{aligned}
\]
we have
\[
\begin{aligned}
 0=W(sT^3)_{123}
 &=2W(2^{-\frac13}sT^3)
 \left(\frac12e_1,\frac12e_1+e_2,e_3\right)
 +2W(2^{-\frac13}sT^3)
 \left(e_1+\frac12e_2,\frac12e_2,e_3\right)\\
 &=\frac12W(2^{-\frac13}sT^3)_{113}
 +2W(2^{-\frac13}sT^3)_{123}
 +\frac12W(2^{-\frac13}sT^3)_{223}\\
 &=\frac12W(2^{-\frac13}sT^3)_{113}
 +\frac12W(2^{-\frac13}sT^3)_{223}\\
 &=W(2^{-\frac13}sT^3)_{112}.
\end{aligned}
\]
Since $s>0$ is arbitrary, we have
$W(sT^3)_{112}=0$ for every $s>0$.
Similarly, we obtain
\[
W(2^{-\frac13}sT^3)_{121}
=W(2^{-\frac13}sT^3)_{211}=0.
\]
Thus $W(sT^3)=0$ for every $s>0$.
Hence 
\begin{equation}\label{eq:n3-even-result}
Z^0(sT^3)=cM^{3,0}(sT^3).
\end{equation}

Next, we determine $Z^1(sT^3)$.
By the $\SL^\pm(3)$-$1$-covariance of $Z^1$,
\begin{equation}\label{eq:n3-odd-permutation}
Z^1(sT^3)_{\pi(i)\pi(j)\pi(k)}
=(\sgn\pi)Z^1(sT^3)_{ijk}
\end{equation}
for every $\pi\in S_3$.
In particular, $Z^1(sT^3)_{iii}=0$ for
$i\in\{1,2,3\}$.
For $a,b>0$, applying
\eqref{eq:dissection-full-components}
with $s=(a+b)^{\frac13}$ and
$\lambda=\frac{a}{a+b}$, we obtain
\[
\begin{aligned}
Z^1((a+b)^{\frac13}T^3)_{123}
&=Z^1(a^{\frac13}T^3)_{123}
 +Z^1(b^{\frac13}T^3)_{123}
+\frac{b}{a+b}Z^1(a^{\frac13}T^3)_{113}
 +\frac{a}{a+b}Z^1(b^{\frac13}T^3)_{223}\\
&=Z^1(a^{\frac13}T^3)_{123}
 +Z^1(b^{\frac13}T^3)_{123}
-\frac{b}{a+b}Z^1(a^{\frac13}T^3)_{112}
 +\frac{a}{a+b}Z^1(b^{\frac13}T^3)_{112}.
\end{aligned}
\]
Taking $\lambda=\frac{b}{a+b}$ yields
\[
Z^1((a+b)^{\frac13}T^3)_{123}
=Z^1(a^{\frac13}T^3)_{123}
 +Z^1(b^{\frac13}T^3)_{123}
+\frac{b}{a+b}Z^1(a^{\frac13}T^3)_{112}
 -\frac{a}{a+b}Z^1(b^{\frac13}T^3)_{112}.
\]
Hence
\begin{equation}\label{eq:n3-homogeneity}
bZ^1(a^{\frac13}T^3)_{112}
=aZ^1(b^{\frac13}T^3)_{112},
\end{equation}
and thus
\begin{equation}\label{eq:n3-odd-additivity}
Z^1((a+b)^{\frac13}T^3)_{123}
=Z^1(a^{\frac13}T^3)_{123}
+Z^1(b^{\frac13}T^3)_{123}.
\end{equation}
Taking $a=s^3$ and $b=1$ in
\eqref{eq:n3-homogeneity} gives
$Z^1(sT^3)_{112}=s^3Z^1(T^3)_{112}$.
By similar arguments and the $\SL^\pm(3)$-$1$-covariance
of $Z^1$, we obtain
\begin{equation}\label{eq:n3-odd-homogeneity}
Z^1(sT^3)_{ijk}=s^3Z^1(T^3)_{ijk}
\end{equation}
for all $i,j,k\in\{1,2,3\}$ with $|\{i,j,k\}|=2$.

Applying \eqref{eq:dissection-full-components}
with $\lambda=\frac12$ and $s=2^{\frac13}$ yields
\[
\begin{aligned}
2Z^1(T^3)_{112}
&=\frac32Z^1(T^3)_{112}
 +\frac12Z^1(T^3)_{122}
 +\frac12Z^1(T^3)_{212}\\
&=\frac32Z^1(T^3)_{112}
 -\frac12Z^1(T^3)_{211}
 -\frac12Z^1(T^3)_{121}.
\end{aligned}
\]
Hence
\begin{equation}\label{eq:n3-odd-relation}
Z^1(T^3)_{112}
+Z^1(T^3)_{121}
+Z^1(T^3)_{211}=0.
\end{equation}
Set $\widetilde c_1=-Z^1(T^3)_{121}$ and
$\widetilde c_2=Z^1(T^3)_{211}$.
Direct calculation with the definition of $e^\times$,
\eqref{eq:n3-odd-permutation},
\eqref{eq:n3-odd-homogeneity} and
\eqref{eq:n3-odd-relation} shows that
\[
Z^1(sT^3)_{ijk}
=s^3\sum_{r=1}^{2}\widetilde c_r(-1)^{3-r}
\bigl(\tau_r(e\otimes e^\times)\bigr)_{ijk}
\]
for all $i,j,k\in\{1,2,3\}$ with $|\{i,j,k\}|\leq2$.
By \eqref{eq:n3-odd-permutation},
$Z^1(sT^3)_{ijk}=\mathcal E_{ijk}Z^1(sT^3)_{123}$
for all $i,j,k\in\{1,2,3\}$ with $|\{i,j,k\}|=3$.
For $t>0$, set
\[
\widetilde\eta(t)
=Z^1(t^{\frac13}T^3)_{123}
-(\widetilde c_1+\widetilde c_2)t
\]
and $\widetilde\eta(0)=0$.
By \eqref{eq:n3-odd-additivity}, $\widetilde\eta$
is a Cauchy function on $[0,\infty)$.
Consequently,
\begin{equation}\label{eq:n3-odd-result}
Z^1(sT^3)
=s^3\sum_{k=1}^{2}\widetilde c_k(-1)^{3-k}
\tau_k(e\otimes e^\times)
+\widetilde\eta(s^3)\mathcal E.
\end{equation}

By \eqref{eq:n3-even-result} and \eqref{eq:n3-odd-result},
\[
Z(sT^3)
=Z^0(sT^3)+Z^1(sT^3)
=cM^{3,0}(sT^3)
+s^3\sum_{k=1}^{2}\widetilde c_k(-1)^{3-k}
\tau_k(e\otimes e^\times)
+\widetilde\eta(s^3)\mathcal E.
\]
Since $V_3(sT^3)=\frac{s^3}{6}$ and
\[
\sum_{u\in N_o(sT^3)}
m_3(F(sT^3,u))\otimes u^\times
=\frac{s^3}{6}e\otimes e^\times,
\]
setting $c_k=6(-1)^{3-k}\widetilde c_k$ for $k=1,2$
and $\eta(t)=\widetilde\eta(6t)$ for $t\geq0$ yields
\[
Z(sT^3)=cM^{3,0}(sT^3)
+\sum_{k=1}^{2}c_k\tau_k\left(
\sum_{u\in N_o(sT^3)}
m_3(F(sT^3,u))\otimes u^\times
\right)+\eta(V_3(sT^3))\mathcal E.
\]
Hence the desired result follows from
Lemma~\ref{lem:simplex-det}.
\end{proof}

\subsection{The case \texorpdfstring{$n\ge4$}{n ≥ 4}}
The case $n=3$ has been established in
Lemmas~\ref{prop:n3p2}, \ref{lem:n3-boundary}
and~\ref{lem:n3-simple}.
We now proceed by induction on $n$.
We first describe the reduction to dimension $n-1$.

\textbf{Induction step.}
The proofs of Theorems~\ref{thm:boundary},
\ref{thm:even} and~\ref{thm:odd}
use the following construction.
Let $Z:\Pno\to(\R^n)^{\otimes p}$ be a map.
Fix $s>0$, $i\in\{1,\ldots,n\}$, and a nonempty proper
subset $K\subset\{1,\ldots,p\}$.
Set $q=|K|$.
Let $\alpha=(\alpha_1,\ldots,\alpha_p)
\in\{1,\ldots,n\}^p$ with $\alpha_k=i$ for
$k\in K$ and $\alpha_k\ne i$ for $k\notin K$.
For $K=\{k_1,\ldots,k_q\}$ with $k_1<\cdots<k_q$, set
$\beta=(\alpha_1,\ldots,\widehat{\alpha_{k_1}},
\ldots,\widehat{\alpha_{k_q}},\ldots,\alpha_p)$,
where $\widehat{\alpha_{k_1}},\ldots,\widehat{\alpha_{k_q}}$
indicate that $\alpha_{k_1},\ldots,\alpha_{k_q}$ are omitted.
Let
$\mathcal P_o(e_i^\perp)
=\{P\in\Pno:P\subset e_i^\perp\}$.
Define
$Z_{s;i;K}:\mathcal P_o(e_i^\perp)
\to(e_i^\perp)^{\otimes(p-q)}$ by
\begin{equation}\label{eq:boundary-reduction}
\bigl(Z_{s;i;K}(P)\bigr)_\beta
=Z([P,se_i])_\alpha.
\end{equation}
If $Z$ is an $\SL(n)$-covariant valuation, then
$Z_{s;i;K}$ is an $\SL(e_i^\perp)$-covariant valuation.
Moreover, if $Z$ is $\SL^\pm(n)$-$\varepsilon$-covariant
for $\varepsilon\in\{0,1\}$, then $Z_{s;i;K}$ is
$\SL^\pm(e_i^\perp)$-$\varepsilon$-covariant.
If $Z$ is simple, then so is $Z_{s;i;K}$.

For $s>0$ and $1\le i\le d\le n$, let
$\phi\in\SL(n)$ satisfy
$\phi e_i=se_i$ and
$\phi e_j=s^{-\frac1{n-1}}e_j$
for all $j\in\{1,\ldots,n\}\setminus\{i\}$.
By the covariance of $Z$, we obtain
\[
Z(sT^d)_\alpha
=Z\bigl(\phi[s^{\frac{n}{n-1}}
\widehat T_i^{\,d-1},e_i]\bigr)_\alpha
=s^{q-\frac{p-q}{n-1}}
Z\bigl([s^{\frac{n}{n-1}}
\widehat T_i^{\,d-1},e_i]\bigr)_\alpha.
\]
Therefore,
\begin{equation}\label{eq:induction-scaling}
Z(sT^d)_\alpha
=s^{q-\frac{p-q}{n-1}}
\bigl(Z_{1;i;K}
(s^{\frac{n}{n-1}}\widehat T_i^{\,d-1})
\bigr)_\beta.
\end{equation}

\textbf{Induction hypothesis.}
Let $n\ge4$.
Assume that Theorems~\ref{thm:boundary},
\ref{thm:even} and~\ref{thm:odd} hold in $\R^{n-1}$
for all $2\le p\le n-1$.

For the lower-dimensional simplices, let
$Z\in\operatorname{TVal}
\bigl(\Pno;(\R^n)^{\otimes p}\bigr)$
and $1\le i\le d<n$.
Theorem~\ref{thm:background-covariant} for $p-q=1$
and the induction hypothesis for $2\le p-q\le n-1$,
together with \eqref{eq:induction-scaling}, yield
\begin{equation}\label{eq:induction-lower}
\begin{aligned}
&Z(sT^d)_\alpha
=s^{q-\frac{p-q}{n-1}}
\bigl(Z_{1;i;K}
(s^{\frac{n}{n-1}}\widehat T_i^{\,d-1})
\bigr)_\beta\\
&=
\begin{cases}
c_0(i;K)s^{q-1}
\mathcal E^{e_i^\perp}_\beta,
& \text{if }p-q=n-1\text{ and }2\le d<n,\\
\bigl(c'_0(i;K)+c_0(i;K)\bigr)s^{q-1}
\mathcal E^{e_i^\perp}_\beta,
& \text{if }p-q=n-1\text{ and }d=1,\\
0,
& \text{otherwise}.
\end{cases}
\end{aligned}
\end{equation}
where $c_0(i;K),c'_0(i;K)\in\R$
are independent of $s$ and $d$.
If $p-q=n-1$, then $p=n$ and $q=1$.

For the full-dimensional simplices, assume that $Z$
is simple. Then $Z_{1;i;K}$ is also simple.
For $P\in\mathcal P_o(e_i^\perp)$, define the
$(p-q)$-th moment tensor on $e_i^\perp$ by
\[
M_{(n-1)}^{p-q,0}(P)
=\int_P x^{\otimes(p-q)}\,d\mathcal H^{n-1}(x),
\]
where $\mathcal H^{n-1}$ denotes the
$(n-1)$-dimensional Hausdorff measure on $e_i^\perp$.

If $Z\in\operatorname{TVal}_0
\bigl(\Pno;(\R^n)^{\otimes p}\bigr)$,
then by Theorem~\ref{thm:background-covariant}
for $p-q=1$ and the induction hypothesis for
$2\le p-q\le n-1$, there exists $c(i;K)\in\R$
such that
\[
Z_{1;i;K}(P)
=c(i;K)M_{(n-1)}^{p-q,0}(P)
\]
for every $P\in\mathcal P_o(e_i^\perp)$.
For $1\le j\le n$, denote by $\gamma_j$ the
multiplicity of $j$ in $\alpha$.
The Dirichlet integral formula gives
\begin{equation}\label{eq:moment-simplex}
\bigl(M^{p,0}(sT^n)\bigr)_\alpha
=
\frac{\prod_{j=1}^n\gamma_j!}{(n+p)!}
s^{n+p}.
\end{equation}
Applying the same formula in $e_i^\perp$,
together with \eqref{eq:induction-scaling},
we obtain
\begin{equation}\label{eq:induction-full-even}
Z(sT^n)_\alpha
=
c(i;K)
\frac{\prod_{j\ne i}\gamma_j!}{(n-1+p-q)!}
s^{n+p},
\end{equation}
where $c(i;K)\in\R$.

If $Z\in\operatorname{TVal}_1
\bigl(\Pno;(\R^n)^{\otimes p}\bigr)$,
set $e^{(i)}=e-e_i$ and take the cross tensors
in $e_i^\perp$.
If $p-q\le n-3$, then
Theorem~\ref{thm:background-covariant} for $p-q=1$
and the induction hypothesis for $2\le p-q\le n-3$,
together with \eqref{eq:induction-scaling}, yield
\begin{equation}\label{eq:induction-full-odd-zero}
Z(sT^n)_\alpha=0.
\end{equation}
If $p-q=n-2$, then the induction hypothesis
and \eqref{eq:induction-scaling} yield
\begin{equation}\label{eq:induction-full-odd-cross}
Z(sT^n)_\alpha
=s^{q-2}\zeta_{i;K}(s^n)
\bigl((e^{(i)})^{\times}\bigr)_\beta,
\end{equation}
where $\zeta_{i;K}:[0,\infty)\to\R$
is a Cauchy function.
If $p-q=n-1$, then $p=n$ and $q=1$.
By the induction hypothesis and
\eqref{eq:induction-scaling}, there exist constants
$c_\ell(i;K)\in\R$ for $1\le\ell\le n-2$
and a Cauchy function $\eta_{i;K}:[0,\infty)\to\R$
such that
\begin{equation}\label{eq:induction-full-odd-top}
Z(sT^n)_\alpha
=s^n\sum_{\ell=1}^{n-2}c_\ell(i;K)
(-1)^{n-1-\ell}
\bigl(\tau_\ell(e^{(i)}\otimes
(e^{(i)})^{\times})\bigr)_\beta
+\eta_{i;K}(s^n)
\mathcal E^{e_i^\perp}_\beta.
\end{equation}

\begin{theorem}\label{thm:boundary}
Let $n\ge3$ and $2\le p\le n$. If
$Z\in\operatorname{TVal}
\bigl(\Pno;(\R^n)^{\otimes p}\bigr)$,
then there exist constants $c_0',c_0\in\R$ such that
\[
Z(P)=
\begin{cases}
\bigl(
c_0'(-1)^{\dim P}\mathbbm{1}_{\relint P}(o)
+c_0V_0(P)
\bigr)\mathcal E,
&\text{if }p=n,\\[1mm]
0,
&\text{if }p<n,
\end{cases}
\]
for every $P\in\Pno$ with $\dim P<n$.
\end{theorem}

\begin{proof}
The case $n=3$ follows from
Lemmas~\ref{prop:n3p2} and~\ref{lem:n3-boundary}.
Now let $n\ge4$.
The proof is divided into two cases.
The first case deals with $Z(\{o\})$ and the second
with $Z(sT^d)$ for $s>0$ and $1\le d<n$.
Let $\alpha=(\alpha_1,\ldots,\alpha_p)
\in\{1,\ldots,n\}^p$.

\textbf{Case 1}
For $t_1,\ldots,t_n>0$ satisfying
$\prod_{j=1}^n t_j=1$, define $\phi\in\SL(n)$ by
$\phi e_j=t_je_j$ for $1\le j\le n$.
By the $\SL(n)$-covariance of $Z$, we have
\[
Z(\{o\})_\alpha
=(\phi\cdot Z(\{o\}))_\alpha
=\left(\prod_{j=1}^n t_j^{\gamma_j}\right)
Z(\{o\})_\alpha,
\]
where $\gamma_j$ denotes the multiplicity of $j$ in $\alpha$.
If $Z(\{o\})_\alpha\ne0$, then the arbitrariness of
$t_1,\ldots,t_n$ implies that
$\gamma_1=\cdots=\gamma_n=\frac{p}{n}$.
Since the $\gamma_j$ are integers,
$Z(\{o\})=0$ if $p<n$.
If $p=n$ and $Z(\{o\})_\alpha\ne0$, then
$\alpha_1,\ldots,\alpha_n$ are pairwise distinct.

For $p=n$ and $\sigma\in S_n$,
define $\phi\in\SL(n)$ by
$\phi e_1=(\operatorname{sgn}\sigma)e_{\sigma(1)}$
and $\phi e_j=e_{\sigma(j)}$ for $2\le j\le n$.
By the $\SL(n)$-covariance of $Z$, we have
\[
Z(\{o\})_{\sigma(1)\cdots\sigma(n)}
=(\phi\cdot Z(\{o\}))_{\sigma(1)\cdots\sigma(n)}
=(\operatorname{sgn}\sigma)Z(\{o\})_{1\cdots n}.
\]
Hence $Z(\{o\})=Z(\{o\})_{1\cdots n}\mathcal E$.

\textbf{Case 2}
Let $s>0$, $1\le d<n$, and $i\in\{1,\ldots,d\}$.
Set $K=\{k\in\{1,\ldots,p\}:\alpha_k=i\}$
and $q=|K|$.
For $d<j\le n$, define $\phi=I+E_{ij}\in\SL(n)$
by $\phi e_j=e_j+e_i$ and $\phi e_k=e_k$ for $k\ne j$.

If $p<n$, then for $1\le q<p$,
\eqref{eq:induction-lower} yields $Z(sT^d)_\alpha=0$,
since $p-q<n-1$.
For $q=p$, by Theorem~\ref{thm:background-symmetric},
\begin{equation}\label{eq:pure-lower-zero}
Z(sT^d)_\alpha
=(\Sym Z(sT^d))_\alpha
=cM^{p,0}(sT^d)_\alpha=0
\end{equation}
for some $c\in\R$.
If $q=0$ for every $i\in\{1,\ldots,d\}$, then
$\alpha_1,\ldots,\alpha_p>d$.
Set $j=\alpha_1$ and $\alpha'=(i,\alpha_2,\ldots,\alpha_p)$.
Since $\phi(sT^d)=sT^d$, $\phi^te_i=e_i+e_j$,
and $\phi^te_k=e_k$ for $k\ne i$, by the
$\SL(n)$-covariance of $Z$, we have
\[
Z(sT^d)_{\alpha'}
=(\phi\cdot Z(sT^d))_{\alpha'}
=Z(sT^d)_{\alpha'}+Z(sT^d)_\alpha.
\]
Hence
\begin{equation}\label{eq:boundary-complement-zero}
Z(sT^d)_\alpha=0.
\end{equation}
Thus $Z(sT^d)=0$ if $p<n$.

If $p=n$, then \eqref{eq:pure-lower-zero} and
\eqref{eq:boundary-complement-zero} still hold.
If $Z(sT^d)_\alpha\ne0$, then $1\le q<p$
for some $i$.
By \eqref{eq:induction-lower}, we have $q=1$
and $\mathcal E^{e_i^\perp}_\beta\ne0$.
Hence
\begin{equation}\label{eq:boundary-distinct-only}
Z(sT^d)_\alpha\ne0
\quad\Longrightarrow\quad
\{\alpha_1,\ldots,\alpha_n\}=\{1,\ldots,n\}.
\end{equation}
By \eqref{eq:boundary-distinct-only}, we may assume that
$\alpha_1,\ldots,\alpha_n$ are pairwise distinct.
For $1\le i\le d<j\le n$, let $k,\ell\in\{1,\ldots,n\}$
satisfy $\alpha_k=i$ and $\alpha_\ell=j$, and set
$\alpha'=(\alpha_1,\ldots,\alpha_{\ell-1},i,
\alpha_{\ell+1},\ldots,\alpha_n)$.
By the $\SL(n)$-covariance of $Z$ and
\eqref{eq:boundary-distinct-only}, we have
\[
0=Z(sT^d)_{\alpha'}
=(\phi\cdot Z(sT^d))_{\alpha'}
=Z(sT^d)_\alpha+Z(sT^d)_{\sigma\alpha},
\]
where $\sigma=(k\,\ell)\in S_n$ and
$\sigma\alpha=(\alpha_{\sigma(1)},\ldots,\alpha_{\sigma(n)})$.
Since every transposition is a composition of
transpositions interchanging indices between
$\{1,\ldots,d\}$ and $\{d+1,\ldots,n\}$, we obtain
\[
Z(sT^d)=Z(sT^d)_{1\cdots n}\mathcal E.
\]

Combining Cases~1 and~2 and arguing as in the proof of
Lemma~\ref{lem:simplex-det}, we obtain
$Z(P)=0$ if $p<n$ and $Z(P)=\Alt Z(P)$ if $p=n$
for every $P\in\Pno$ with $\dim P<n$.
For $p=n$, denote by $\psi:\Pno\to\R$ the map
satisfying $\Alt Z(P)=\psi(P)\mathcal E$.
Then $\psi$ is an $\SL(n)$-invariant valuation.
By Theorem~\ref{thm:background-scalar},
\[
\psi(P)
=c_0'(-1)^{\dim P}\mathbbm{1}_{\relint P}(o)
+c_0V_0(P)+\eta(V_n(P)),
\]
where $c_0',c_0\in\R$ and
$\eta:[0,\infty)\to\R$ satisfies Cauchy's
functional equation.
For $\dim P<n$, we have $V_n(P)=0$, $\eta(0)=0$,
and $Z(P)=\psi(P)\mathcal E$.
This completes the proof.
\end{proof}

\subsection{Simple valuations in
\texorpdfstring{$\operatorname{TVal}_0$}{TVal0} 
and 
\texorpdfstring{$\operatorname{TVal}_1$}{TVal1}}

\begin{theorem}\label{thm:even}
Let $n\ge3$ and $p\ge2$ be such that $p\le n$.
If $Z\in\operatorname{TVal}_0
\bigl(\Pno;(\R^n)^{\otimes p}\bigr)$
is simple, then there exists constant $c\in\R$ such that
\[
Z(P)=cM^{p,0}(P)
\]
for every $P\in\Pno$.
\end{theorem}

\begin{proof}
The case $n=3$ follows from Lemmas~\ref{prop:n3p2}
and~\ref{lem:n3-simple}. Now let $n\ge4$.
By Theorem~\ref{thm:background-symmetric},
$\Sym Z=cM^{p,0}$ for some $c\in\R$.
Set $W=Z-cM^{p,0}$. Then
$W\in\operatorname{TVal}_0
\bigl(\Pno;(\R^n)^{\otimes p}\bigr)$
is simple and satisfies $\Sym W=0$.
Let $s>0$ and
$\alpha=(\alpha_1,\ldots,\alpha_p)
\in\{1,\ldots,n\}^p$.
By the $\SL^\pm(n)$-$0$-covariance of $W$,
\[
W(sT^n)_{\pi(\alpha_1)\cdots\pi(\alpha_p)}
=W(sT^n)_\alpha
\]
for every $\pi\in S_n$.
If $\alpha_1,\ldots,\alpha_p$ are all equal
or pairwise distinct, then
\[
W(sT^n)_\alpha=(\Sym W(sT^n))_\alpha=0.
\]

Let $i\in\{1,\ldots,n\}$ and $\ell\in\{1,\ldots,p\}$.
Set $K=\{k\in\{1,\ldots,p\}:\alpha_k=i\}$
and $q=|K|$.
For $1\le q<p$, applying
\eqref{eq:induction-full-even} to $W$ yields
\[
W(sT^n)_\alpha
=c(i;K)
\frac{\prod_{j\ne i}\gamma_j!}
{(n-1+p-q)!}s^{n+p},
\]
where $\gamma_j$ denotes the multiplicity of $j$
in $\alpha$ and $c(i;K)\in\R$ depends only on $i$
and $K$.

If $q=1$, choose $\alpha_1,\ldots,\alpha_p$
to be pairwise distinct with $\alpha_\ell=i$.
Then $K=\{\ell\}$ and
\[
0=W(sT^n)_\alpha
=c(i;\{\ell\})\frac{s^{n+p}}{(n+p-2)!}.
\]
Hence $c(i;\{\ell\})=0$.

If $2\le q<p$, choose $\alpha$ such that
$\alpha_k=i$ for $k\in K$, $\alpha_k\ne i$ for
$k\notin K$, and $\alpha_k\ne\alpha_m$ for
distinct $k,m\notin K$.
Let $\ell\notin K$ and set $j=\alpha_\ell\ne i$.
Since $c(j;\{\ell\})=0$, by
\eqref{eq:induction-full-even}, we have
\[
W(sT^n)_\alpha
=c(i;K)\frac{\prod_{m\ne i}\gamma_m!}
{(n-1+p-q)!}s^{n+p}
=c(j;\{\ell\})\frac{\prod_{m\ne j}\gamma_m!}
{(n+p-2)!}s^{n+p}
=0.
\]
Thus $c(i;K)=0$ for all $1\le q<p$,
and hence $W(sT^n)=0$.

By Lemma~\ref{lem:simplex-det} and the simplicity of $W$,
we obtain $W=0$.
Thus $Z(P)=cM^{p,0}(P)$ for every $P\in\Pno$.
\end{proof}

\begin{theorem}\label{thm:odd}
Let $n\ge3$ and $p\ge2$ be such that $p\le n$. If
$Z\in\operatorname{TVal}_1
\bigl(\Pno;(\R^n)^{\otimes p}\bigr)$
is simple, then there exist constants
$c_1,\ldots,c_{n-1}\in\R$ and Cauchy functions
$\zeta,\eta:[0,\infty)\to\R$ such that
\[
Z(P)
=
\begin{cases}
\displaystyle
\sum_{k=1}^{n-1}c_k(-1)^{n-k}\tau_k
\left(\sum_{u\in \mathcal{N}_o(P)}
m_n(F(P,u))\otimes u^\times\right)
+\eta(V_n(P))\mathcal E,
&\text{if }p=n,\\[1mm]
\bigl(M_\zeta^{0,1}(P)\bigr)^\times,
&\text{if }p=n-1,\\[1mm]
0,
&\text{if }p\le n-2.
\end{cases}
\]
for every $P\in\Pno$.
\end{theorem}

\begin{proof}
The case $n=3$ follows from Lemmas~\ref{prop:n3p2}
and~\ref{lem:n3-simple} and the decomposition
$Z=Z^0+Z^1$. Now let $n\ge4$.
Let $s>0$ and $\alpha=(\alpha_1,\ldots,\alpha_p)
\in\{1,\ldots,n\}^p$.
By the $\SL^\pm(n)$-$1$-covariance of $Z$,
\begin{equation}\label{eq:odd-permutation}
Z(sT^n)_{\pi(\alpha_1)\cdots\pi(\alpha_p)}
=(\sgn\pi)Z(sT^n)_\alpha
\end{equation}
for every $\pi\in S_n$.
If $|\{\alpha_1,\ldots,\alpha_p\}|\le n-2$,
there exist distinct
$i,j\in\{1,\ldots,n\}\setminus\{\alpha_1,\ldots,\alpha_p\}$.
Taking $\pi=(i\,j)$ in \eqref{eq:odd-permutation}, we obtain
\begin{equation}\label{eq:odd-vanishing}
Z(sT^n)_\alpha
=-Z(sT^n)_\alpha=0.
\end{equation}

\textbf{Case 1} Suppose $p\le n-2$.
By \eqref{eq:odd-vanishing}, $Z(sT^n)=0$ for every $s>0$.

\textbf{Case 2} Suppose $p=n-1$.
Taking $i=n-1$ and $K=\{n-1\}$ in
\eqref{eq:induction-full-odd-cross}, we obtain
\[
Z(sT^n)_{1\cdots n-1}
=s^{-1}\zeta_{n-1;\{n-1\}}(s^n).
\]
By \eqref{eq:odd-permutation}, \eqref{eq:odd-vanishing}
and the definition of $e^\times$,
\begin{equation}\label{eq:Arcross}
Z(sT^n)=s^{-1}\zeta_{n-1;\{n-1\}}(s^n)e^\times.
\end{equation}
For $s>0$, we have
$N_o(sT^n)=\{\frac{e}{\sqrt n}\}$,
$h_{sT^n}(\frac{e}{\sqrt n})=\frac{s}{\sqrt n}$,
and $V(sT^n,\frac{e}{\sqrt n})=\frac{s^n}{n!}$.
Set $\zeta(t)=\zeta_{n-1;\{n-1\}}(n!t)$ for $t\ge0$.
Consequently,
\begin{equation}\label{eq:Azeta-simplex}
\bigl(M_\zeta^{0,1}(sT^n)\bigr)^\times
=s^{-1}\zeta\left(\frac{s^n}{n!}\right)e^\times.
\end{equation}
By \eqref{eq:Arcross} and \eqref{eq:Azeta-simplex},
\[
Z(sT^n)=\bigl(M_\zeta^{0,1}(sT^n)\bigr)^\times.
\]

\textbf{Case 3} Suppose $p=n$.
If $|\{\alpha_1,\ldots,\alpha_n\}|\le n-2$,
then \eqref{eq:odd-vanishing} gives
$Z(sT^n)_\alpha=0$.
If $|\{\alpha_1,\ldots,\alpha_n\}|=n$,
then \eqref{eq:odd-permutation} gives
\begin{equation}\label{eq:hE}
Z(sT^n)_\alpha
=Z(sT^n)_{1\cdots n}\mathcal E_\alpha.
\end{equation}
For $t>0$, taking $s=t^{\frac1n}$, $i=n$ and $K=\{n\}$ in
\eqref{eq:induction-full-odd-top}, we obtain
\[
Z(t^{\frac1n}T^n)_{1\cdots n}
=ct+\eta_{n;\{n\}}(t)
\]
for some $c\in\R$.
If $|\{\alpha_1,\ldots,\alpha_n\}|=n-1$,
choose $i,k\in\{1,\ldots,n\}$ such that
$\alpha_k=i$ and $\alpha_r\ne i$ for all $r\ne k$,
and set $K=\{k\}$.
Then $q=1$, $p-q=n-1$ and
$\mathcal E^{e_i^\perp}_\beta=0$.
It follows from \eqref{eq:induction-full-odd-top} that
\begin{equation}\label{eq:odd-homogeneity}
Z(sT^n)_\alpha=s^nZ(T^n)_\alpha.
\end{equation}
Let $1\le k<\ell<m\le n$ be such that
$\alpha_k=\alpha_\ell$ and $\alpha_m\ne\alpha_k$.
We first consider the case $k=1$, $\ell=2$ and $m=3$
with $\alpha_1=\alpha_2=1$ and $\alpha_3=2$.
Taking $\lambda=\frac12$ and $s=2^{\frac1n}$ in
\eqref{eq:dissection-full-components}, and using
\eqref{eq:odd-permutation}, \eqref{eq:odd-vanishing}
and \eqref{eq:odd-homogeneity}, we obtain
\[
2Z(T^n)_{112\alpha_4\cdots\alpha_n}
=\frac32 Z(T^n)_{112\alpha_4\cdots\alpha_n}
-\frac12 Z(T^n)_{121\alpha_4\cdots\alpha_n}
-\frac12 Z(T^n)_{211\alpha_4\cdots\alpha_n}.
\]
Hence
\[
Z(T^n)_{112\alpha_4\cdots\alpha_n}
+Z(T^n)_{121\alpha_4\cdots\alpha_n}
+Z(T^n)_{211\alpha_4\cdots\alpha_n}=0.
\]
Similarly, we obtain
\begin{equation}\label{eq:triangle-general}
Z(T^n)_{\alpha_1\cdots\alpha_k\cdots
\alpha_\ell\cdots\alpha_m\cdots\alpha_n}
+Z(T^n)_{\alpha_1\cdots\alpha_k\cdots
\alpha_m\cdots\alpha_\ell\cdots\alpha_n}
+Z(T^n)_{\alpha_1\cdots\alpha_m\cdots
\alpha_\ell\cdots\alpha_k\cdots\alpha_n}=0.
\end{equation}

For $s>0$, we have $N_o(sT^n)=\{\frac{e}{\sqrt n}\}$,
$F(sT^n,\frac{e}{\sqrt n})=s\widetilde T^{n-1}$ and
$\mathcal H^{n-1}(s\widetilde T^{n-1})
=\frac{\sqrt n\,s^{n-1}}{(n-1)!}$.
Since $m_n(s\widetilde T^{n-1})
=\frac{\sqrt n\,s^n}{n!}e$, we obtain
\begin{equation}\label{eq:B-simplex}
\sum_{u\in N_o(sT^n)}
m_n(F(sT^n,u))\otimes u^\times
=\frac{s^n}{n!}e\otimes e^\times.
\end{equation}
For $1\le k\le n-1$, set
\[
\widetilde c_k:=-n!Z(T^n)_{1\cdots(n-1)k}.
\]
Set $\widetilde\eta(0)=0$ and
\[
\widetilde\eta(t):=Z((n!t)^{\frac1n}T^n)_{1\cdots n}
-t\sum_{k=1}^{n-1}\widetilde c_k
\]
for $t>0$.
Clearly, $\widetilde\eta$ is a Cauchy function on $[0,\infty)$.
Define $\widetilde Z:\Pno\to(\R^n)^{\otimes n}$ by
\[
\widetilde Z(P)
:=\sum_{k=1}^{n-1}\widetilde c_k(-1)^{n-k}\tau_k
\left(\sum_{u\in \mathcal{N}_o(P)}
m_n(F(P,u))\otimes u^\times\right)
+\widetilde\eta(V_n(P))\mathcal E
\]
for every $P\in\Pno$.
Since $P\mapsto\widetilde\eta(V_n(P))\mathcal E$
is a simple $\SL^\pm(n)$-$1$-covariant valuation,
Lemma~\ref{lem:Bvaluation} implies that
$\widetilde Z\in\operatorname{TVal}_1
\bigl(\Pno;(\R^n)^{\otimes n}\bigr)$ is simple.
Consequently, \eqref{eq:odd-homogeneity} and
\eqref{eq:triangle-general} also hold with $Z$
replaced by $\widetilde Z$.

By \eqref{eq:B-simplex} and the definitions of
$\tau_k$ and $e^\times$, we obtain
\[
\widetilde Z(sT^n)_\alpha
=\frac{s^n}{n!}\sum_{k=1}^{n-1}
\widetilde c_k(-1)^{n-k}\sum_{j=1}^n
\mathcal E_{\alpha_1\cdots
\widehat{\alpha_k}\cdots\alpha_nj}
+\widetilde\eta\left(\frac{s^n}{n!}\right)\mathcal E_\alpha.
\]
It follows from \eqref{eq:odd-vanishing} and \eqref{eq:hE}
that $\widetilde Z(sT^n)_\alpha=Z(sT^n)_\alpha$
whenever $|\{\alpha_1,\ldots,\alpha_n\}|\ne n-1$.
For $1\le k\le n-1$, by \eqref{eq:odd-homogeneity},
we have
\[
\widetilde Z(sT^n)_{1\cdots(n-1)k}
=-\frac{s^n}{n!}\widetilde c_k
=s^nZ(T^n)_{1\cdots(n-1)k}
=Z(sT^n)_{1\cdots(n-1)k}.
\]
Hence \eqref{eq:odd-permutation} yields
$\widetilde Z(sT^n)_\alpha=Z(sT^n)_\alpha$
for $|\{\alpha_1,\ldots,\alpha_n\}|=n-1$
with $\alpha_k=\alpha_n$ for some $1\le k\le n-1$.
For the remaining case $\alpha_k=\alpha_\ell$
with $1\le k<\ell<n$,
\eqref{eq:triangle-general} with $m=n$ and
\eqref{eq:odd-homogeneity} imply that
$\widetilde Z(sT^n)_\alpha=Z(sT^n)_\alpha$.
Consequently, $Z(sT^n)=\widetilde Z(sT^n)$
for every $s>0$.

By simplicity and Lemma~\ref{lem:simplex-det},
the desired result follows.
\end{proof}

We now prove
Theorems~\ref{thm:mainPo-low},
\ref{thm:mainPo-cross}, and \ref{thm:mainPo-top}.

\begin{proof}[Proof of Theorems~\ref{thm:mainPo-low},
\ref{thm:mainPo-cross}, and~\ref{thm:mainPo-top}]
The ``if'' parts follow from
Theorems~\ref{thm:background-symmetric}
and~\ref{thm:background-scalar},
Section~\ref{Valuations and covariance},
and Section~\ref{Levi-Civita tensor}.

For the ``only if'' parts, let
$Z\in\operatorname{TVal}
\bigl(\Pno;(\R^n)^{\otimes p}\bigr)$.
With $c_0',c_0\in\R$ as in Theorem~\ref{thm:boundary},
define
\[
\overline Z(P)=
\begin{cases}
Z(P)-
\bigl(
c_0'(-1)^{\dim P}\mathbbm{1}_{\relint P}(o)
+c_0V_0(P)
\bigr)\mathcal E,
&\text{if }p=n,\\[1mm]
Z(P),
&\text{if }p<n,
\end{cases}
\]
for every $P\in\Pno$.
By Theorem~\ref{thm:boundary},
$\overline Z$ is a simple $\SL(n)$-covariant valuation.
By Section~\ref{sec:parity},
$\overline Z=\overline Z^0+\overline Z^1$,
where $\overline Z^0$ and $\overline Z^1$
are simple valuations.
Theorems~\ref{thm:even} and~\ref{thm:odd}
determine $\overline Z^0$ and $\overline Z^1$,
respectively, which, together with the definition
of $\overline Z$, yield Theorems~\ref{thm:mainPo-low},
\ref{thm:mainPo-cross}, and~\ref{thm:mainPo-top}.
\end{proof}

\section{Extensions to \texorpdfstring{$\Pn$}{Pn}}
\label{sec:all}
In this section, we extend the classification of
$\SL(n)$-covariant tensor valuations from $\Pno$ to $\Pn$.
We first consider the case $n\ge3$.

\begin{theorem}\label{thm:mainall-low}
Let $n-2\ge p\ge2$.
A map $Z:\Pn\to(\R^n)^{\otimes p}$ is an
$\SL(n)$-covariant valuation if and only if there exist
constants $c_1,c_2\in\R$ such that
\[
Z(P)=c_1M^{p,0}(P)+c_2M^{p,0}([o,P])
\]
for every $P\in\Pn$.
\end{theorem}

\begin{theorem}\label{thm:mainall-cross}
Let $n\ge3$.
A map $Z:\Pn\to(\R^n)^{\otimes(n-1)}$ is an
$\SL(n)$-covariant valuation if and only if there exist
constants $c_1,c_2\in\R$ and Cauchy functions
$\zeta_1,\zeta_2:\R\to\R$ such that
\[
Z(P)=c_1M^{n-1,0}(P)+c_2M^{n-1,0}([o,P])
+\bigl(M_{\zeta_1}^{0,1}(P)\bigr)^\times
+\bigl(M_{\zeta_2}^{0,1}([o,P])\bigr)^\times
\]
for every $P\in\Pn$.
\end{theorem}

\begin{theorem}\label{thm:mainall-top}
Let $n\ge3$.
A map $Z:\Pn\to(\R^n)^{\otimes n}$ is an
$\SL(n)$-covariant valuation if and only if there exist
constants $c_1,c_2,c_0',c_0,\widetilde c_0,a_k,b_k\in\R$
$(1\le k\le n-1)$ and Cauchy functions
$\eta_1,\eta_2:\R\to\R$ such that
\[
\begin{aligned}
Z(P)={}&c_1M^{n,0}(P)+c_2M^{n,0}([o,P])\\
&+\sum_{k=1}^{n-1}a_k\tau_k\left(
\sum_{u\in \mathcal{N}_o(P)}m_n(F(P,u))\otimes u^\times\right)\\
&+\sum_{k=1}^{n-1}b_k\tau_k\left(
\sum_{u\in N_o([o,P])}m_n(F([o,P],u))\otimes u^\times\right)\\
&+\Bigl(c_0'(-1)^{\dim P}\mathbbm{1}_{\relint P}(o)
+c_0V_0(P)+\widetilde c_0\mathbbm{1}_P(o)\\
&\qquad+\eta_1(V_n(P))+\eta_2(V_n([o,P]))\Bigr)\mathcal E
\end{aligned}
\]
for every $P\in\Pn$.
\end{theorem}

\begin{proof}[Proof of Theorems~\ref{thm:mainall-low},
\ref{thm:mainall-cross}, and~\ref{thm:mainall-top}]
For $P,Q\in\Pn$ with $P\cup Q\in\Pn$, we have
$[o,P\cup Q]=[o,P]\cup[o,Q]$ and
$[o,P\cap Q]=[o,P]\cap[o,Q]$.
Moreover, $[o,\phi P]=\phi[o,P]$ for every
$P\in\Pn$ and $\phi\in\SL(n)$.
The ``if'' parts follow from
Theorems~\ref{thm:background-scalar-all}
and~\ref{thm:background-symmetric-all}
as well as Sections~\ref{Levi-Civita tensor}
and~\ref{Valuations and covariance}.

For the ``only if'' parts, let
$Z\in\operatorname{TVal}(\Pn;(\R^n)^{\otimes p})$.
By Lemma~\ref{lem:two-family}, it suffices to determine
the values of $Z$ on $sT^d$ for $0\le d\le n$
and on $s\widetilde T^{d-1}$ for $1\le d\le n$,
for every $s>0$.
Since $Z(sT^d)$ is determined by
Theorems~\ref{thm:mainPo-low}, \ref{thm:mainPo-cross},
and~\ref{thm:mainPo-top}, it remains to determine
$Z(s\widetilde T^{d-1})$.

Set $Z(\varnothing)=0$. By Groemer's extension theorem,
$Z$ extends uniquely to a valuation on finite unions of convex
polytopes (see \cite[Theorems~6.2.1 and~6.2.3]{Schneider}).
We denote the extension by the same symbol $Z$.
Uniqueness of the extension implies that it is still
$\SL(n)$-covariant.
For $P\in\Pno$ with $\dim P=d\ge1$, denote by $D(P)$ the union
of the $(d-1)$-dimensional faces of $P$ that do not contain $o$.
Set $D(\{o\})=\varnothing$. Then $D(sT^d)=s\widetilde T^{d-1}$
for every $s>0$ and $1\le d\le n$.
Define $\widehat Z:\Pno\to(\R^n)^{\otimes p}$ by
$\widehat Z(P)=Z(D(P)).$
Let $P,Q\in\Pno$ with $P\cup Q\in\Pno$. 
For $u\in\mathbb S^{n-1}$, let $R_u=\{tu:t\ge0\}$
and write
\[
 P\cap R_u=[o,au],\qquad Q\cap R_u=[o,bu],
\]
where $a,b\ge0$.
By construction, $D(P)\cap R_u=\varnothing$ if $a=0$
and $D(P)\cap R_u=\{au\}$ if $a>0$.
The same description applies to $Q$, $P\cup Q$,
and $P\cap Q$.
Since
\[
(P\cup Q)\cap R_u
=[o,\max\{a,b\}u],\quad
(P\cap Q)\cap R_u
=[o,\min\{a,b\}u],
\]
we obtain
\[
\mathbbm{1}_{D(P\cup Q)}+\mathbbm{1}_{D(P\cap Q)}
=\mathbbm{1}_{D(P)}+\mathbbm{1}_{D(Q)}.
\]
Consequently,
\[
\begin{aligned}
D(P\cup Q)\cup D(P\cap Q)&=D(P)\cup D(Q),\\
D(P\cup Q)\cap D(P\cap Q)&=D(P)\cap D(Q).
\end{aligned}
\]
The valuation property of the extension of $Z$ yields
\[
\widehat Z(P\cup Q)+\widehat Z(P\cap Q)
=\widehat Z(P)+\widehat Z(Q).
\]
For every $P\in\Pno$ and $\phi\in\SL(n)$,
\[
\widehat Z(\phi P)=Z(D(\phi P))=Z(\phi D(P))
=\phi\cdot Z(D(P))=\phi\cdot\widehat Z(P).
\]
Thus $\widehat Z\in\operatorname{TVal}(\Pno;(\R^n)^{\otimes p})$.
By definition, $\widehat Z(\{o\})=0$ and
\begin{equation}\label{eq:opposite-simplex-extension}
\widehat Z(sT^d)=Z(s\widetilde T^{d-1})
\end{equation}
for every $s>0$ and $1\le d\le n$.

For $2\leq p\leq n-2$, Theorem~\ref{thm:mainPo-low}
gives constants $c_1,c_2\in\R$ such that
\[
Z(P)=c_1M^{p,0}(P),\qquad
\widehat Z(P)=c_2M^{p,0}(P)
\]
for every $P\in\Pno$.
For $i=1,2$, define $G_i:\Pn\to(\R^n)^{\otimes p}$ by
$G_i(P)=c_iM^{p,0}(P)$
for every $P\in\Pn$.
Then $G_1,G_2$ are simple valuations in
$\operatorname{TVal}(\Pn;(\R^n)^{\otimes p})$.
In particular,
\[
Z(P)=G_1(P),\qquad
\widehat Z(P)=G_2(P)
\]
for every $P\in\Pno$.

For $p=n-1$, Theorem~\ref{thm:mainPo-cross}
gives constants $c_1,c_2\in\R$ and Cauchy functions
$\zeta_1,\zeta_2$ such that
\[
\begin{aligned}
Z(P)&=c_1M^{n-1,0}(P)
 +\bigl(M_{\zeta_1}^{0,1}(P)\bigr)^\times,\\
\widehat Z(P)&=c_2M^{n-1,0}(P)
 +\bigl(M_{\zeta_2}^{0,1}(P)\bigr)^\times
\end{aligned}
\]
for every $P\in\Pno$.
Extend each $\zeta_i$ to $\R$ as an odd function,
that is, $\zeta_i(-t)=-\zeta_i(t)$ for $t>0$ and
$i=1,2$.
For $i=1,2$, define $G_i:\Pn\to(\R^n)^{\otimes(n-1)}$
by
$G_i(P)=c_iM^{n-1,0}(P)
 +\bigl(M_{\zeta_i}^{0,1}(P)\bigr)^\times$
for every $P\in\Pn$.
Then $G_1,G_2$ are simple valuations in
$\operatorname{TVal}(\Pn;(\R^n)^{\otimes(n-1)})$.
In particular,
\[
Z(P)=G_1(P),\qquad
\widehat Z(P)=G_2(P)
\]
for every $P\in\Pno$.

For $p=n$, by Theorem~\ref{thm:mainPo-top},
there exist constants $c_0',a,b,c_1,c_2,c_{i,k}\in\R$ $(i=1,2,\ 1\le k\le n-1)$
and Cauchy functions
$\eta_1,\eta_2:[0,\infty)\to\R$ such that
\[
\begin{aligned}
Z(P)
={}&c_1M^{n,0}(P)
+\sum_{k=1}^{n-1}c_{1,k}\tau_k\left(
\sum_{u\in \mathcal{N}_o(P)}
m_n(F(P,u))\otimes u^\times
\right)\\
&+\bigl(c_0'(-1)^{\dim P}
\mathbbm{1}_{\relint P}(o)
+aV_0(P)+\eta_1(V_n(P))\bigr)\mathcal E,\\
\widehat Z(P)
={}&c_2M^{n,0}(P)
+\sum_{k=1}^{n-1}c_{2,k}\tau_k\left(
\sum_{u\in \mathcal{N}_o(P)}
m_n(F(P,u))\otimes u^\times
\right)\\
&+\bigl(b(V_0(P)-(-1)^{\dim P}
\mathbbm{1}_{\relint P}(o))
+\eta_2(V_n(P))\bigr)\mathcal E
\end{aligned}
\]
for every $P\in\Pno$.
Since $\widehat Z(\{o\})=0$, the coefficients of
$V_0(P)$ and $(-1)^{\dim P}\mathbbm{1}_{\relint P}(o)$
are opposite.
For $i=1,2$, extend $\eta_i$ to $\R$ by setting
$\eta_i(-t)=-\eta_i(t)$ for $t>0$, and define
$G_i:\Pn\to(\R^n)^{\otimes n}$ by
\[
G_i(P)
=c_iM^{n,0}(P)
+\sum_{k=1}^{n-1}c_{i,k}\tau_k\left(
\sum_{u\in \mathcal{N}_o(P)}
m_n(F(P,u))\otimes u^\times
\right)
+\eta_i(V_n(P))\mathcal E.
\]
Then $G_1,G_2$ are simple
$\SL(n)$-covariant valuations on $\Pn$.
Consequently, for every $P\in\Pno$,
\[
\begin{aligned}
Z(P)&=G_1(P)
+\bigl(c_0'(-1)^{\dim P}
\mathbbm{1}_{\relint P}(o)+aV_0(P)\bigr)\mathcal E,\\
\widehat Z(P)&=G_2(P)
+b\bigl(V_0(P)-(-1)^{\dim P}
\mathbbm{1}_{\relint P}(o)\bigr)\mathcal E.
\end{aligned}
\]

Define $Z':\Pn\to(\R^n)^{\otimes p}$ by
\[
Z'(P)=
\begin{cases}
G_1(P)-G_2(P)+G_2([o,P]),
& 2\le p\le n-1,\\[2mm]
\begin{aligned}
&G_1(P)-G_2(P)+G_2([o,P])\\
&\quad+\bigl(c_0'(-1)^{\dim P}\mathbbm{1}_{\relint P}(o)
+bV_0(P)+(a-b)\mathbbm{1}_P(o)\bigr)\mathcal E,
\end{aligned}
& p=n,
\end{cases}
\]
for every $P\in\Pn$.
By the ``if'' parts, $Z'$ is an
$\SL(n)$-covariant valuation on $\Pn$.
By construction, $Z'=Z$ on $\Pno$.
For $s>0$ and $1\le d\le n$, we have
$[o,s\widetilde T^{d-1}]=sT^d$,
$o\notin s\widetilde T^{d-1}$ and
$o\notin\relint(sT^d)$. 
Hence, by the simplicity of $G_1$ and $G_2$,
\[
Z'(s\widetilde T^{d-1})
=
\begin{cases}
G_2(sT^d),&\text{if }p<n,\\[4pt]
G_2(sT^d)+b\mathcal E,&\text{if }p=n.
\end{cases}
\]
In both cases, the representation of $\widehat Z$ and
\eqref{eq:opposite-simplex-extension} give
\[
Z'(s\widetilde T^{d-1})
=\widehat Z(sT^d)=Z(s\widetilde T^{d-1}).
\]
By Lemma~\ref{lem:two-family}, we obtain $Z'=Z$ on $\Pn$.
\end{proof}

We now turn to the case $p=n=2$, considered by Wang
\cite[Theorem~1.4]{Wang} and, in the contravariant setting,
by Li and Ma \cite[Theorem~6.3]{LiMa}.
A vertex $v$ of $P\in\mathcal P^2$ is visible from the origin if
$[o,v]\cap P=\{v\}$.
Denote by $v_1,\ldots,v_r$ the vertices of $P$ visible from
the origin, with the convention that $[o,v_1,\ldots,v_r]=\{o\}$
if $r=0$.
The valuation $\mathbb E$ is extended to $\mathcal P^2$
by setting
\[
 \mathbb E(P)=\mathbb E([o,P])-\mathbb E([o,v_1,\ldots,v_r])
\]
for $P\in\mathcal P^2$ with $o\notin P$.
This identity also holds for $P\in\Ptwoo$, since then
$[o,P]=P$ and $[o,v_1,\ldots,v_r]=\{o\}$.

\begin{lemma}\label{lem:E-extension}
The map $\mathbb E:\mathcal P^2\to(\R^2)^{\otimes2}$
is an $\SL(2)$-covariant valuation.
\end{lemma}

\begin{proof}
By \cite[Lemma~2.5]{Wang}, $\mathbb E$ is an
$\SL(2)$-covariant valuation on $\Ptwoo$.
As in the proof of Theorem~\ref{thm:mainall-top},
the map $P\mapsto\mathbb E([o,P])$ is therefore an
$\SL(2)$-covariant valuation on $\mathcal P^2$.
It remains to show that
$P\mapsto\mathbb E([o,v_1,\ldots,v_r])$
is an $\SL(2)$-covariant valuation.
For $\phi\in\SL(2)$, the vertices of $\phi P$ visible
from $o$ are precisely $\phi v_1,\ldots,\phi v_r$, since
$[o,\phi v]\cap\phi P=\phi([o,v]\cap P)$ for every vertex
$v$ of $P$.
By the $\SL(2)$-covariance of $\mathbb E$ on $\Ptwoo$,
\[
 \mathbb E([o,\phi v_1,\ldots,\phi v_r])
 =\mathbb E(\phi[o,v_1,\ldots,v_r])
 =\phi\cdot\mathbb E([o,v_1,\ldots,v_r]).
\]
To verify the valuation property, let $K\subset\R^2$
be a nonempty compact convex set and denote by
$\pi_K:\R^2\to K$ the metric projection onto $K$.
For $x\in\R^2$, $\pi_K(x)$ is the unique point in $K$
such that
\[
 \|x-\pi_K(x)\|\leq\|x-y\|
 \qquad\text{for all }y\in K.
\]
For $P\in\mathcal P^2$ and $u\in\mathbb S^1$, set
\[
 x(P,u)=
 \begin{cases}
 \pi_{F(P,u)}(o),&h_P(u)=0,\\
 o,&h_P(u)\ne0.
 \end{cases}
\]
We claim that
\begin{equation}\label{eq:E-visible}
 \mathbb E([o,v_1,\ldots,v_r])
 =\sum_{u\in\mathbb S^1}x(P,u)^{\otimes2},
\end{equation}
where at most two summands are nonzero.
If $o\in P$, both sides vanish.
Otherwise, $o$ is a vertex of $[o,P]$ and
\[
 \{u\in\mathbb S^1:h_P(u)=0\}
 =N([o,P])\setminus N_o([o,P])=\{u_1,u_2\}.
\]
Since $x(P,u_i)$ is the unique visible vertex in $F(P,u_i)$,
\[
 F([o,v_1,\ldots,v_r],u_i)=[o,x(P,u_i)],
 \qquad i=1,2.
\]
If $\dim[o,P]=1$, then $x(P,u_1)=x(P,u_2)$.
This proves \eqref{eq:E-visible}.

Let $P,Q\in\mathcal P^2$ with $P\cup Q\in\mathcal P^2$
and fix $u\in\mathbb S^1$.
Without loss of generality, assume that $h_P(u)\ge h_Q(u)$.
If $h_P(u)>h_Q(u)$, then for $x\in F(P,u)$
and $y\in F(Q,u)$,
\[
 [x,y]\setminus\{y\}\subseteq(P\cup Q)\setminus Q
 \subseteq P.
\]
Since $P$ is closed, $F(Q,u)\subseteq P$.
It follows that
\[
 F(P\cup Q,u)=F(P,u),\qquad
 F(P\cap Q,u)=F(Q,u).
\]
If $h_P(u)=h_Q(u)$, then
\[
 F(P\cup Q,u)=F(P,u)\cup F(Q,u).
\]
Since $F(P\cup Q,u)$ is convex,
$F(P,u)\cap F(Q,u)\ne\varnothing$.
Hence
\[
 F(P\cap Q,u)=F(P,u)\cap F(Q,u).
\]
If $h_P(u)=h_Q(u)\ne0$, then
\[
 x(P\cup Q,u)=x(P\cap Q,u)=x(P,u)=x(Q,u)=o.
\]
If $h_P(u)=h_Q(u)=0$, then $F(P,u)$ and $F(Q,u)$
are intersecting intervals in $u^\perp$.
Interchanging $P$ and $Q$ if necessary, assume that
$\|x(P,u)\|\leq\|x(Q,u)\|$.
It follows that
\[
 x(Q,u)\in F(P,u)\cap F(Q,u).
\]
Consequently, in all cases,
\[
 x(P\cup Q,u)^{\otimes2}+x(P\cap Q,u)^{\otimes2}
 =x(P,u)^{\otimes2}+x(Q,u)^{\otimes2}.
\]
\end{proof}

\begin{theorem}\label{thm:mainall-planar}
Let $n=2$. A map $Z:\mathcal P^2\to(\R^2)^{\otimes2}$ is an
$\SL(2)$-covariant valuation if and only if there exist
constants $c_1,c_2,b_1,b_2,a_1,a_2,c_0',c_0,\widetilde c_0\in\R$
and Cauchy functions $\zeta_1,\zeta_2,\eta_1,\eta_2:\R\to\R$
such that
\begin{equation}\label{eq:mainall-planar}
\begin{aligned}
 Z(P)={}&c_1M^{2,0}(P)+c_2M^{2,0}([o,P])
 +b_1\mathbb E(P)+b_2\mathbb E([o,P])\\
 &+\sum_{u\in \mathcal{N}_o(P)}
 \frac{\zeta_1(V(P,u))}{h_P(u)^2}\,(u^\times)^{\otimes2}
 +\sum_{u\in N_o([o,P])}
 \frac{\zeta_2(V([o,P],u))}{h_{[o,P]}(u)^2}\,(u^\times)^{\otimes2}\\
 &+a_1\sum_{u\in \mathcal{N}_o(P)}
 m_2(F(P,u))\otimes u^\times
 +a_2\sum_{u\in N_o([o,P])}
 m_2(F([o,P],u))\otimes u^\times\\
 &+\Bigl(c_0'(-1)^{\dim P}\mathbbm{1}_{\relint P}(o)
 +c_0V_0(P)+\widetilde c_0\mathbbm{1}_P(o)\\
 &\qquad+\eta_1(V_2(P))+\eta_2(V_2([o,P]))\Bigr)\mathcal E
\end{aligned}
\end{equation}
for every $P\in\mathcal P^2$.
\end{theorem}

\begin{proof}
For the ``if'' part, let $\zeta:\R\to\R$ be a Cauchy function.
By \cite[Theorem~3.3]{LiMa}, the map
\[
 P\longmapsto
 \sum_{u\in \mathcal{N}_o(P)}
 \frac{\zeta(V(P,u))}{h_P(u)^2}\,u^{\otimes2}
\]
is an $\SL(2)$-contravariant valuation on $\mathcal P^2$.
Applying the linear map determined by
$x\otimes y\mapsto x^\times\otimes y^\times$
and using \eqref{eq:cross-transform}, we obtain that
\[
 P\longmapsto
 \sum_{u\in \mathcal{N}_o(P)}
 \frac{\zeta(V(P,u))}{h_P(u)^2}\,(u^\times)^{\otimes2}
\]
is an $\SL(2)$-covariant valuation on $\mathcal P^2$.
For $P,Q\in\mathcal P^2$ with $P\cup Q\in\mathcal P^2$, we have
$[o,P\cup Q]=[o,P]\cup[o,Q]$ and
$[o,P\cap Q]=[o,P]\cap[o,Q]$.
Moreover, $[o,\phi P]=\phi[o,P]$ for every
$P\in\mathcal P^2$ and $\phi\in\SL(2)$.
Since $M^{2,0}$ is an $\SL(2)$-covariant valuation,
the ``if'' part follows from
Lemmas~\ref{lem:Bvaluation} and~\ref{lem:E-extension},
Theorem~\ref{thm:background-scalar-all} and
Section~\ref{Levi-Civita tensor}.

For the ``only if'' part, let $Z:\mathcal P^2\to(\R^2)^{\otimes2}$
be an $\SL(2)$-covariant valuation.
As in the proof of Theorem~\ref{thm:mainall-low},
\ref{thm:mainall-cross}, and~\ref{thm:mainall-top}],
the map $\widehat Z:\Ptwoo\to(\R^2)^{\otimes2}$
defined by $\widehat Z(P)=Z(D(P))$ is an
$\SL(2)$-covariant valuation.
By definition, $\widehat Z(\{o\})=0$ and
\[
 \widehat Z(sT^d)=Z(s\widetilde T^{d-1})
\]
for every $s>0$ and $d=1,2$.
By Theorem~\ref{thm:planar}, both $Z|_{\Ptwoo}$ and $\widehat Z$
have the form \eqref{eq:planar}.
With $\mathbb E$ as in Lemma~\ref{lem:E-extension}, define
$G_i:\mathcal P^2\to(\R^2)^{\otimes2}$ for $i=1,2$ by
\[
\begin{aligned}
 G_i(P)={}&d_iM^{2,0}(P)+r_i\mathbb E(P)
 +\sum_{u\in \mathcal{N}_o(P)}
 \frac{\alpha_i(V(P,u))}{h_P(u)^2}\,(u^\times)^{\otimes2}
 +q_i\sum_{u\in \mathcal{N}_o(P)}m_2(F(P,u))\otimes u^\times\\
 &+\Bigl(\lambda_i(-1)^{\dim P}\mathbbm{1}_{\relint P}(o)
 +\mu_i\mathbbm{1}_P(o)+\beta_i(V_2(P))\Bigr)\mathcal E.
\end{aligned}
\]
Here $d_i,r_i,q_i,\lambda_i,\mu_i\in\R$ and
$\alpha_i,\beta_i:[0,\infty)\to\R$ are Cauchy functions
extended to $\R$ by setting $\alpha_i(-t)=-\alpha_i(t)$
and $\beta_i(-t)=-\beta_i(t)$ for $t>0$.
Since $\mathbbm{1}_P(o)=V_0(P)$ on $\Ptwoo$, we can choose
the constants and Cauchy functions so that $G_1(P)=Z(P)$
and $G_2(P)=\widehat Z(P)$ for every $P\in\Ptwoo$.
By the ``if'' part, both $G_1$ and $G_2$ are
$\SL(2)$-covariant valuations on $\mathcal P^2$.

We show that
\[
 Z(P)=G_1(P)-G_2(P)+G_2([o,P])
\]
for every $P\in\mathcal P^2$.
If $P\in\Ptwoo$, the identity follows from $[o,P]=P$
and $G_1(P)=Z(P)$.
Now let $P=s\widetilde T^{d-1}$ with $s>0$ and $d=1,2$.
Since $o\notin P$, we have
$\mathbbm{1}_{\relint P}(o)=\mathbbm{1}_P(o)=0$.
Since every vertex of $P$ is visible from $o$, we have
$[o,v_1,\ldots,v_r]=[o,P]$ and hence $\mathbb E(P)=0$
by the definition of the extension.
As $\dim P<2$, we have $M^{2,0}(P)=0$ and $V_2(P)=0$.
Moreover, by Lemma~\ref{lem:Bvaluation},
\[
 \sum_{u\in \mathcal{N}_o(P)}m_2(F(P,u))\otimes u^\times=0.
\]
If $d=1$, then $\mathcal{N}(P)=\mathcal{N}_o(P)=\varnothing$.
If $d=2$, then $\mathcal{N}(P)=\mathcal{N}_o(P)=\{u,-u\}$. 
Since
\[
 V(P,-u)=-V(P,u),\qquad
 \frac{(-u)^\times}{h_P(-u)}
 =\frac{u^\times}{h_P(u)}
\]
and $\alpha_i(-t)=-\alpha_i(t)$ for $t\in\R$, we obtain
\[
 \sum_{v\in \mathcal{N}_o(P)}
 \frac{\alpha_i(V(P,v))}{h_P(v)^2}\,(v^\times)^{\otimes2}
 =0.
\]
Thus $G_1(P)=G_2(P)=0$. 
Since $[o,P]=sT^d$, we obtain
\[
 G_1(P)-G_2(P)+G_2([o,P])
 =G_2(sT^d)
 =\widehat Z(sT^d)=Z(P).
\]
Since both sides are $\SL(2)$-covariant valuations,
the identity follows from Lemma~\ref{lem:two-family}.
Noting that
\[
 (-1)^{\dim[o,P]}\mathbbm{1}_{\relint[o,P]}(o)
 =(-1)^{\dim P}\mathbbm{1}_{\relint P}(o),
 \qquad
 \mathbbm{1}_{[o,P]}(o)=V_0(P),
\]
we obtain \eqref{eq:mainall-planar}.
\end{proof}

\section*{Acknowledgments}
The authors would like to thank the anonymous referees for their
careful reading and valuable comments. The first author is supported
by the National Natural Science Foundation of China
(Grant No.~12141101) and the Science and Technology Research Program
of Chongqing Municipal Education Commission
(Grant No.~KJZD-K202500503).

\end{document}